\documentclass[11pt,reqno]{amsart}
\usepackage{amsmath,amssymb,mathtools}
\usepackage{lmodern}
\usepackage{tikz}
\usepackage[hidelinks]{hyperref}
\hypersetup{pdftitle={Non-attainment of the Ahlfors regular conformal dimension of the standard Sierpi\'nski carpet},pdfauthor={Hao Chen, Haiping Jiao, and Hua Qiu}}
\newtheorem{theorem}{Theorem}[section]
\newtheorem{lemma}[theorem]{Lemma}
\newtheorem{proposition}[theorem]{Proposition}
\newtheorem{corollary}[theorem]{Corollary}

\theoremstyle{definition}
\newtheorem{definition}[theorem]{Definition}
\theoremstyle{plain}
\numberwithin{equation}{section}
\DeclareMathOperator{\osc}{osc}
\DeclareMathOperator{\diam}{diam}

\theoremstyle{remark}
\newtheorem{remark}[theorem]{Remark}

\newcommand{\dd}{\mathrm d}
\newcommand{\R}{\mathbb R}
\makeatletter
\newcommand{\papercontents}{%
  \begingroup
  \small
  \setlength{\baselineskip}{10.4pt}%
  \renewcommand{\l@section}{\@tocline{1}{4pt}{1pc}{}{}}%
  \renewcommand{\l@subsection}{\@tocline{2}{0pt}{2pc}{4pc}{}}%
  \kern-9pt\relax%
  \tableofcontents
  \kern-26pt\relax%
  \endgroup
}
\makeatother
\title[Non-attainment on the Sierpi\'nski carpet]{Non-attainment of the Ahlfors regular conformal dimension of the Sierpi\'nski~carpet}

\author{Hao Chen}
\address{School of Mathematical Sciences, Nanjing University, Nanjing, China}
\email{652023210004@smail.nju.edu.cn}

\author{Haiping Jiao}
\address{School of Mathematical Sciences, Nanjing University, Nanjing, China}
\email{hpjiao@smail.nju.edu.cn}

\author{Hua Qiu}
\address{School of Mathematics, Nanjing University, Nanjing 210093, P. R. China}
\email{huaqiu@nju.edu.cn}
\thanks{The research of HQ was supported by the National Natural Science
Foundation of China under its General Program (Grant No.~12471087)
and Key Program (Grant No.~12531004).}

\subjclass[2020]{Primary 30L10; Secondary 31C45}
\keywords{standard Sierpi\'nski carpet, Ahlfors regular conformal dimension, quasisymmetry, nonlinear resistor network}
\date{}

\begin{document}
\begin{abstract}
We prove that the Ahlfors regular conformal dimension of the standard Sierpi\'nski carpet is not attained. This answers an open problem raised by Bonk and Kleiner. 
\end{abstract}
\maketitle

\setcounter{tocdepth}{2}
\papercontents

\section{Introduction}

The standard Sierpi\'nski carpet \(K\), a classical example in the geometry and analysis of fractals, is obtained from \([0,1]^2\) by repeatedly dividing each remaining square into nine equal squares and removing the open middle square. In this paper, we prove that the Ahlfors regular conformal dimension of \(K\) is not attained by any Ahlfors regular metric quasisymmetrically equivalent to the Euclidean metric \(d\). This answers a question of Bonk and Kleiner \cite[Problem~6.2]{BK}.

 In 1989, Pansu \cite{Pansu} introduced conformal dimension in his study of the boundaries at infinity of negatively curved manifolds. The  conformal dimension of a metric space is the infimum of the Hausdorff dimensions of its quasisymmetric images. Restricting this infimum to images that admit an Ahlfors regular measure gives the Ahlfors regular conformal dimension. This notion was implicit in the work of Bourdon and Pajot \cite[Section~0.2]{BP}. In 2005, Bonk and Kleiner \cite{BK} gave an explicit definition and studied the consequences of attainment for Gromov hyperbolic groups with \(2\)-sphere boundary. We refer to the monograph of Mackay and Tyson~\cite{MT} for  related theory and applications.

\begin{definition}\label{def:arc}
 Let \((X,\rho)\) be a metric space.
\begin{enumerate}
    \item We say a metric \(\theta\) on \(X\) belongs to the \textit{conformal gauge} \(\mathcal{QS}(X,\rho)\) if \(\operatorname{id}:(X,\rho)\to(X,\theta)\) is a homeomorphism and there is an increasing homeomorphism \(\eta_{\mathrm{QS}}:[0,\infty)\to[0,\infty)\) such that
\begin{equation}\label{eq:qs}
\frac{\theta(x,y)}{\theta(x,z)}
\le \eta_{\mathrm{QS}}\!\left(\frac{\rho(x,y)}{\rho(x,z)}\right)
\qquad(x,y,z\in X \text{ pairwise distinct}).
\end{equation}
This condition says that the identity map is \textit {quasisymmetric} \cite{TV80}.
    \item Let $\theta$ be a metric on $X$. Write \(B_\theta(x,r)=\{y\in X:\theta(x,y)<r\}\) and \(\diam_\theta X=\sup_{x,y\in X}\theta(x,y)\).
    We say a Borel measure \(\mu\) on \((X,\theta)\) is \textit{\(s\)-Ahlfors regular} for \(\theta\) if there is a constant \(C\ge1\) such that
\begin{equation}\label{eq:ball-mass}
C^{-1}r^s\le \mu(B_\theta(x,r))\le Cr^s
\quad (x\in  X,\ 0<r\le \diam_\theta  X).
\end{equation}
     \item The Ahlfors regular conformal dimension of $( X,\rho)$ is defined as
\[
\dim_{\mathrm{ARC}}(X,\rho)
=\inf\bigl\{s>0:\ \exists\,\theta\in\mathcal{QS}(X,\rho),\
          \exists\,\mu\ \text{\(s\)-Ahlfors regular for \(\theta\)}\bigr\}.
\]
We say $\dim_{\mathrm{ARC}}(X,\rho)$ is \textit{attained} if the infimum in the definition above is a minimum.
\end{enumerate}
\end{definition}

The attainment problem has played an important role in
	geometric group theory. In particular, Bonk and Kleiner
	\cite[Theorem~1.1]{BK} proved that if the boundary of a Gromov hyperbolic
	group is homeomorphic to $\mathbb S^2$ and its Ahlfors regular
	conformal dimension is attained, then the group admits a
	discrete, cocompact, and isometric action on $\mathbb H^3$.
	Thus, the attainment problem is closely related to
	Cannon's conjecture~\cite[Conjecture~5.1]{CS98}.

	For the standard Sierpi\'nski carpet \(K\), even the exact value of $\dim_{\mathrm{ARC}}(K,d)$ is still unknown.
	Several estimates have been obtained through different
	approaches. Tyson's lower bound is based on the fact that
	 \(K\) contains a Cantor comb  \([0,1]\times C\), where \(C\) is the middle-thirds Cantor set, giving
	$1+\log_3 2\le \dim_{\mathrm{ARC}}(K,d)$
	\cite{Tyson}. Keith and Laakso subsequently showed that
	the  conformal dimension of the carpet is
	strictly smaller than its Euclidean Hausdorff dimension
	$\dim_{\mathrm H}(K,d)=\log_3 8$  \cite[Corollary~1.0.5]{KL}. Recently,
	Eriksson-Bique  \cite[Theorem~1.6 and Corollary~1.7]{EB} proved
	that the conformal Hausdorff dimension, the conformal
	Assouad dimension and the Ahlfors regular conformal
	dimension coincide for  compact, connected and locally connected quasiself-similar metric spaces, including the standard Sierpi\'nski carpet.
	On the other hand, Kigami constructed quasisymmetrically
	equivalent Ahlfors regular metrics and obtained the upper
	bound
	$
	\dim_{\mathrm{ARC}}(K,d)
	\le \log_3\left(\frac{9+\sqrt{41}}{2}\right)
	$
	 \cite[Corollary~6.6]{Kigami}.
	
	More generally, Carrasco Piaggio established a
	critical-exponent characterization of the Ahlfors regular
	conformal dimension in terms of combinatorial modulus
	 for compact spaces admitting an Ahlfors regular metric in their conformal gauge \cite[Theorem~1.3]{Car}. Building on this viewpoint, Kwapisz~ \cite[Theorem~1.2]{Kwap}
	developed a $p$-resistance approach to the conformal
	dimension of the standard Sierpi\'nski carpet. In particular,
	he identified $\dim_{\mathrm{ARC}}(K,d)$ as the critical
	exponent associated with $p$-resistance on finite graph
	approximations and obtained the rigorous  computer-assisted bounds \cite[Sections~5 and~7]{Kwap}
	\[
	1.765225\leq \dim_{\mathrm{ARC}}(K,d)\leq 1.806703.
	\]

	 Kwapisz \cite[Sections~1.3 and~1.9]{Kwap} used a network potential and its dual as coordinates for maps on finite approximations of \(K\).
    He conjectured that these maps converge to a quasisymmetric homeomorphism from \(K\) onto a planar slit carpet whose path metric has Hausdorff dimension \(p=\dim_{\mathrm{ARC}}(K,d)\) \cite[Conjecture~1.5]{Kwap}.
    The pullback of the path metric would attain \(p\) if the slit carpet admitted a \(p\)-Ahlfors regular measure.

 Our main result rules out the existence of a metric in the conformal gauge of \(K\) that admits a \(p\)-Ahlfors regular measure.
\begin{theorem}\label{thm:main}
Let \(K\) be the standard Sierpi\'nski carpet, equipped with the Euclidean distance \(d\) in $\mathbb{R}^2$. Let \(p=\dim_{\mathrm{ARC}}(K,d)\). Then
\[
\bigl\{(\theta,\mu):\ \theta\in\mathcal{QS}(K,d),\
     \mu\text{ is \(p\)-Ahlfors regular on }(K,\theta)\bigr\}
=\varnothing.
\]
\end{theorem}

	The attainment problem for the standard Sierpi\'nski
	carpet was explicitly raised by Bonk and Kleiner
	\cite[Problem~6.2, p.~243]{BK}. This problem is also closely
	related to the existence of  a Loewner metric in the
	conformal gauge of \(K\).

	 In 2006, Kleiner~\cite[Conjecture~7.5]{Kleiner} proposed a fundamental
	conjecture in this direction. In particular, it predicts that a self-similar
	space satisfying the combinatorial Loewner property (CLP) \cite[Definition~2.4]{BKCLP}
	is quasi-M\"obius homeomorphic to a Loewner space. 	Later, Bourdon and Kleiner proved that \(K\) satisfies the CLP
	\cite[Theorem~4.1]{BKCLP}.
	Recently, Anttila and Eriksson-Bique \cite{AEBCLP} gave
	counterexamples to Kleiner's conjecture.
	 Even so, Kleiner's question of whether the standard
	Sierpi\'nski carpet is quasi-M\"obius homeomorphic to a Loewner space
	\cite[Question~8.3]{Kleiner}  remained open.

	 The CLP links this question to the attainment problem.
	Cheeger and Eriksson-Bique observed that,
	for a compact metric space \(X\) satisfying the CLP, any
	metric and measure attaining the Ahlfors regular conformal dimension
	of \(X\) make \(X\) a Loewner space \cite[Section~1.6]{CE}.
	Conversely, by Tyson's theorem,
	any Ahlfors regular Loewner metric in the conformal gauge of \(K\)
	attains \(\dim_{\mathrm{ARC}}(K,d)\) \cite[Corollary~1.7]{Tyson98}.
	Thus, \(K\) admits a Loewner metric in its conformal gauge if and only if
	its Ahlfors regular conformal dimension is attained.
	Consequently, Theorem~\ref{thm:main} rules out
	the Loewner uniformization of \(K\) predicted by Kleiner's conjecture.

	There is also a substantial analytic theory concerning
	resistance, Dirichlet forms, and $p$-energies on the
	standard Sierpi\'nski carpet.  In the early 1990s, Barlow and Bass~\cite{BB} and Kusuoka and Zhou~\cite{KZ}
	 studied resistance and diffusion on the carpet.
	
	Recently, Shimizu constructed $p$-energies and
	associated energy measures on generalized Sierpi\'nski
	carpets for $p>\dim_{\mathrm{ARC}}$
	\cite{Shimizu}.
	 For \(p=2\), this construction recovers the Dirichlet form associated with the diffusion on the standard carpet.
	Subsequently, Murugan and Shimizu
	constructed self-similar $p$-energies and corresponding
	$p$-energy measures on the standard Sierpi\'nski carpet
	for every $p\in(1,\infty)$~\cite{MS}. 
		In particular, they established a necessary condition \cite[Theorem~1.7]{MS}
		for the attainment of the Ahlfors regular conformal
		dimension: if the infimum is attained, then any  measure \(\mu\) that is
		\(p\)-Ahlfors regular for some \(\theta\in\mathcal{QS}(K,d)\) must be comparable, up to multiplicative constants,
		to the $p$-energy measure associated with some continuous
		function in their $(1,p)$-Sobolev space, where $p=\dim_{\mathrm{ARC}}(K,d)$.

	Very recently, Anttila and Eriksson-Bique proved that
	Cartesian products $K^k$, $k\ge 2$, equipped with the
	$\ell^\infty$-product metric (which is bi-Lipschitz
	equivalent to the Euclidean product metric), do not attain
	their Ahlfors regular conformal dimensions
	\cite[Theorem~1.1]{AEB}. Their approach is based on
	Sobolev spaces, energy measures, and a blow-up analysis.
	However, the non-attainment problem for the standard
	Sierpi\'nski carpet itself, corresponding to $k=1$,
	remained open. Theorem~\ref{thm:main} resolves this
	remaining case.

	We prove Theorem~\ref{thm:main} by contradiction.
	 Suppose that some metric
	\(\theta\in\mathcal{QS}(K,d)\) admits a \(p\)-Ahlfors regular Borel measure \(\mu\),
	where \(p=\dim_{\mathrm{ARC}}(K,d)\).
	We use potentials on finite networks approximating \(K\) to define a ratio
	at each scale. Its maximum is at least \(c_0>0\) at every scale considered,
	but geometric decay eventually forces it below \(c_0\). This gives a contradiction.

    The rest of the paper is organized as follows.
    
	In Section~\ref{sec:net}, we construct a planar lattice
	$p$-network and its dual $q$-network, where $q=p/(p-1)$,  and use
	Kwapisz's $p$-resistance estimates and planar network duality
	\cite[Corollary~1.4 and Proposition~2.5]{Kwap}
	 to study the unit potential and the dual potential.
    
	In Section~\ref{sec:tangent}, we compare local energies
	with the measure $\mu$ on the subsquares of a suitable
	square to bound the oscillations of both potentials.
    
	In Section~\ref{sec:hole}, we use these estimates to
	obtain a lower bound for the oscillation of the unit
	potential along paths and find two adjacent squares
	above a hole. On these two squares, the dual potential stays strictly above or strictly below its value at the hole. 
	
	In Section~\ref{sec:wall}, we subtract the value at the hole from the dual
	potential to get a new potential. We compare this potential
	with its reflection across the common side of the two squares selected in Section~\ref{sec:hole} and finally deduce a contradiction.

\section{Lattice \texorpdfstring{$p$}{p}-networks
	and their duals}\label{sec:net}
	In this section, we define the level-\(n\) lattice
	\(p\)-network and its dual \(q\)-network. We also
	construct cutoff functions and paths, and prove
	estimates that will be used in the next sections.
	For background on \(p\)-harmonic potentials and planar
	network duality, see Kwapisz~\cite[Sections~2.3 and~2.5]{Kwap}.

\subsection{Networks and potentials}\label{sec:primal-dual}
 Let
\[
   q=\frac{p}{p-1}.
\]
Then $1/p +1/q=1$ and $q>2$ since $1<p<2$.

For a finite graph \(G\), write \(V(G)\) for its vertices,
\(E(G)\) for its oriented edges (each edge counted twice,
once in each direction), and \(E(G)^{1/2}\) for its
unoriented edges (each represented once by an arbitrarily
chosen orientation). For \(e\in E(G)\), denote its reverse by \(\bar e\), and
its starting and ending vertices by \(e^-\) and \(e^+\),
respectively. For \(e\in E(G)^{1/2}\), we use the same
notation \(e^-\) and \(e^+\) for its starting and ending
vertices. For \(e\in E(G)\) or \(e\in E(G)^{1/2}\), define
\(\Delta_e u=u(e^+)-u(e^-)\) for a function \(u\) defined
on \(V(G)\). For \(A\subset V(G)\), put
\[
\widehat E(A)=
\{e\in E(G)^{1/2}:e^-\in A\text{ or }e^+\in A\}.
\]
	For \(s>1\), let \(\{\omega_e\}_{e\in E(G)}\)
	be positive edge weights satisfying
	\[
	\omega_e=\omega_{\bar e}
	\qquad(e\in E(G)).
	\]
Put
\[
\begin{aligned}
	J_s(t)&=|t|^{s-2}t\quad(t\ne0),\qquad J_s(0)=0,\\
	E_s(u)&=\sum_{e\in E(G)^{1/2}}\omega_e|\Delta_e u|^s,
	\quad u:V(G)\to\mathbb R,\\
	\Lambda_u(v)&=-\sum_{\substack{e\in E(G)\\e^-=v}}
	\omega_e J_s(\Delta_e u)
	=\frac1s\frac{\partial E_s(u)}{\partial u(v)},
	\quad u:V(G)\to\mathbb R,\ v\in V(G).
\end{aligned}
\]
\(E_s\) is called an \textit{\(s\)-energy} on \(G\), while
\(\Lambda_u(v)\) is called the \textit{\(s\)-current} flowing out of
\(v\). We say \(u\) is \textit{\(s\)-harmonic} at \(v\) if
\(\Lambda_u(v)=0\). A graph \(G\) equipped
with an \(s\)-energy as above is called
an \textit{\(s\)-network}.

Let \(Q^{(0)}=[0,1]^2\) and \(\mathcal A=\{0,1,2\}^2\setminus\{(1,1)\}\).
For \(a\in\mathcal A\), set \(F_a(x)=(x+a)/3\) for \(x\in\mathbb R^2\).
For a word \(\alpha=a_1\cdots a_n\in\mathcal A^n\), write \(|\alpha|=n\),
\(F_\alpha=F_{a_1}\circ\cdots\circ F_{a_n}\), and \(Q_\alpha^{(n)}=F_\alpha(Q^{(0)})\).
We take \(\mathcal A^0=\{\emptyset\}\) and \(F_\emptyset=\operatorname{id}\).
The family of \textit{retained squares of level \(n\)} is
\(\mathcal Q_n=\{Q_\alpha^{(n)}:\alpha\in\mathcal A^n\}\).
The standard Sierpi\'nski carpet \(K\) is given by
\[
 K=\bigcap_{n\ge0}\ \bigcup_{Q\in\mathcal Q_n}Q.
\]
The \textit{central hole} removed from \(Q_\alpha^{(n)}\) is \(J_\alpha^{(n+1)}=F_\alpha((1/3,2/3)^2)\).
For both squares and holes, we omit the address, the level, or both when they are clear.

For an axis-parallel square \(Q\), write \(\ell(Q)\) for its side length and \(\partial Q\) for its boundary.
Number its vertices \(v_i(Q)\) and sides \(I_i(Q)\), \(1\le i\le4\), counterclockwise, starting with the lower-left vertex and the bottom side, respectively.
For \(v,w\in\mathbb R^2\), write \(v=(x(v),y(v))\) and let \([v,w]\) denote the line segment joining them.

	We now introduce the level-\(n\) lattice network
	and its dual. See \cite[Sections~1.4 and~1.8]{Kwap}
	for the corresponding networks.

\begin{definition}[Lattice $p$-network]\label{def:primal}
Let $G_n=(V(G_n),E(G_n))$, where $V(G_n)=\{v_i(Q^{(n)}): Q^{(n)}\in\mathcal{Q}_n,1\le i\le 4\}$ and $E(G_n)=\{(v,w):v,w\in V(G_n),\exists \>Q^{(n)}\in \mathcal{Q}_n,\ i\in\{1,2,3,4\},\> \text{such that}\> [v,w]=I_i(Q^{(n)})\}$. We can view the edge $(v,w)\in E(G_n)^{1/2}$ just as $[v,w]$. Write \(E_n=E(G_n)\) and \(E_n^{1/2}=E(G_n)^{1/2}\). For each \(e\in E_n^{1/2}\), set
\[
 \begin{gathered}
 c_e=\#\{Q^{(n)}\in\mathcal Q_n:e\subset\partial Q^{(n)}\}\in\{1,2\},\\
 E_p^{(n)}(u)=\sum_{e\in E_n^{1/2}}c_e|\Delta_e u|^p
       =\sum_{Q^{(n)}\in\mathcal Q_n}\sum_{e\in E_n^{1/2}, e\subset\partial Q^{(n)}}|\Delta_e u|^p, \quad u:V(G_n)\to \mathbb{R}.
 \end{gathered}
\]
We just write $E_p$ for $E_p^{(n)}$ with a little abuse of notation. 
Then $(G_n, E_p)$ is a connected $p$-network. We call it the \textit{level $n$ lattice $p$-network}.
\end{definition}



\begin{definition}[Dual $q$-network]\label{def:dual}

(1) Let
\[
\mathcal J_n=\{J_\alpha^{(k)}:
1\le k\le n,\ |\alpha|=k-1\}
\]
be the collection of all holes removed up to level \(n\).
For each \(Q^{(n)}\in\mathcal Q_n\) and
\(J\in\mathcal J_n\), let \(v_{Q^{(n)}}^*\) and
\(v_J^*\) denote their centres, respectively.
For each \(e\in E_n^{1/2}\), let \(m_e\) denote
its midpoint.
 We define \(G_n^*=(V(G_n^*),E(G_n^*))\). Here
\[
V(G_n^*)=\{v_{Q^{(n)}}^*:Q^{(n)}\in\mathcal Q_n\}
\cup\{v_J^*:J\in\mathcal J_n\}\cup
\{m_e:e\in E_n^{1/2},\ e\subset\partial Q^{(0)}\}.
\]
Set $E(G_n^*)=\{e^*:e\in E(G_n)\}$. We call $e^*$ the \textit{dual edge} of $e$. The dual edge $e^*$ is given by the following table. Let \(Q^{(n)}\ne Q'^{(n)}\in \mathcal{Q}_n\) and \(J\in\mathcal J_n\).
\[
\begin{array}{ll}
\text{Position of }e & \text{Endpoints of }e^*\\[2pt]
e\subset\partial Q^{(n)}\cap\partial Q'^{(n)} & v_{Q^{(n)}}^*,\ v_{Q'^{(n)}}^*\\
e\subset\partial Q^{(n)}\cap\partial J & v_{Q^{(n)}}^*,\ v_J^*\\
e\subset\partial Q^{(n)}\cap\partial Q^{(0)} & v_{Q^{(n)}}^*,\ m_e
\end{array}
\]
In the first or second case above, orient \(e^*\) from \(e_*^-\) to \(e_*^+\) by taking \(e_*^-\) on the right of \(e^-\to e^+\) and \(e_*^+\) on its left. For the last case, if \(e\) points counterclockwise on \(\partial Q^{(0)}\), then set \(e_*^-=m_e\) and \(e_*^+=v_{Q^{(n)}}^*\), and otherwise reverse the orientation.
	In the first two cases of the table, draw \(e^*\)
	as the union of the two line segments joining
	its endpoints to \(m_e\). In the last case,
	draw \(e^*\) as the line segment joining
	\(v_{Q^{(n)}}^*\) to \(m_e\).

(2) Write $E_n^*=E(G_n^*), E_n^{*,1/2}=E(G_n^*)^{1/2}$ for simplicity. Define \(c_{e^*}=c_e^{1-q}\) and 
\[
   E_q^{*,(n)}(u^*)=\sum_{e^*\in E_n^{*,1/2}} c_{e^*} |\Delta_{e^*}u^*|^q, \quad u^*: V(G_n^*)\to \mathbb R.
\]
Just write $E_q^*$ for $E_q^{*,(n)}$ with a little abuse of notation. Then $(G_n^*,E_q^*)$ is a connected $q$-network. We call it the \textit{level $n$ dual $q$-network}.
We write \(\Lambda^*_{u^*}\) for the corresponding \(q\)-current.

(3) 
	For \(h^*:V(G_n^*)\to\mathbb R\), we extend
	\(h^*\) to the midpoints of edges not contained
	in \(\partial Q^{(0)}\) as follows.
\begin{equation}\label{eq:dual-midpoint-reading}
h^*(m_e)=
\begin{cases}
\tfrac12\bigl(h^*(v_{Q^{(n)}}^*)+h^*(v_{Q'^{(n)}}^*)\bigr),&e\subset\partial Q^{(n)}\cap\partial Q'^{(n)},\quad Q^{(n)}\ne Q'^{(n)},\\
h^*(v_J^*),& e\subset\partial J .
\end{cases}
\end{equation}
\end{definition}

See Figure~\ref{fig:primal-dual-network} for the primal and dual
networks at level \(1\), including the relative orientations of \(e\) and \(e^*\),
and Figure~\ref{fig:dual-network-level-two} for the dual network at level \(2\).

\begin{figure}[htbp]
	\centering
	\begin{tikzpicture}[x=1.03cm,y=1.03cm,every node/.style={font=\small}]
		
		\begin{scope}
			\fill[black!5] (0,0) rectangle (3,3);
			\fill[gray!18] (1,1) rectangle (2,2);
			
			\draw[gray!65,line width=.55pt]
			(1,0)--(1,3)
			(2,0)--(2,3)
			(0,1)--(3,1)
			(0,2)--(3,2);
			
			\draw[thick] (0,0) rectangle (3,3);
			
			\foreach \x in {0,1,2,3}
			\foreach \y in {0,1,2,3}
			\fill (\x,\y) circle (1.3pt);
			
			\draw[very thick,black,->]
			(1,.15)--(1,.85);
			\node[right,black] at (1,.65) {$e$};
			
			\node[below] at (1.5,-.34) {(a) lattice network};
		\end{scope}
		
		\begin{scope}[xshift=5.4cm]
			\fill[black!3] (0,0) rectangle (3,3);
			\fill[gray!18] (1,1) rectangle (2,2);
			
			\draw[gray!45,line width=.45pt]
			(1,0)--(1,3)
			(2,0)--(2,3)
			(0,1)--(3,1)
			(0,2)--(3,2)
			(0,0) rectangle (3,3);
			
			\draw[thick]
			(.5,.5)--(1.5,.5)--(2.5,.5)--(2.5,1.5)
			--(2.5,2.5)--(1.5,2.5)--(.5,2.5)
			--(.5,1.5)--cycle;
			
			\draw[thick]
			(.5,1.5)--(1.5,1.5)--(2.5,1.5)
			(1.5,.5)--(1.5,1.5)--(1.5,2.5);
			
			\foreach \t in {.5,1.5,2.5} {
				\draw[thick]
				(\t,.5)--(\t,0)
				(\t,2.5)--(\t,3)
				(.5,\t)--(0,\t)
				(2.5,\t)--(3,\t);
				
				\draw[fill=white,line width=.55pt]
				(\t,0) circle (1.8pt)
				(\t,3) circle (1.8pt)
				(0,\t) circle (1.8pt)
				(3,\t) circle (1.8pt);
			}
			
			\foreach \x/\y in {
				.5/.5,1.5/.5,2.5/.5,
				2.5/1.5,2.5/2.5,1.5/2.5,
				.5/2.5,.5/1.5}
			\fill (\x,\y) circle (1.7pt);
			
			\fill (1.5,1.5)
			++(-.065,-.065) rectangle ++(.13,.13);
			
			\draw[very thick,black,->]
			(1.38,.5)--(.62,.5);
			\node[below,black] at (1,.43) {$e^*$};
			
			\node[below] at (1.5,-.34) {(b) dual network};
		\end{scope}
		
	\end{tikzpicture}
	\caption{The level-$1$ primal and dual networks.
		In (b), the primal edges are shown in gray.
		The arrows show the orientations of a primal edge
		$e$ and its dual edge $e^*$.}
	\label{fig:primal-dual-network}
\end{figure}
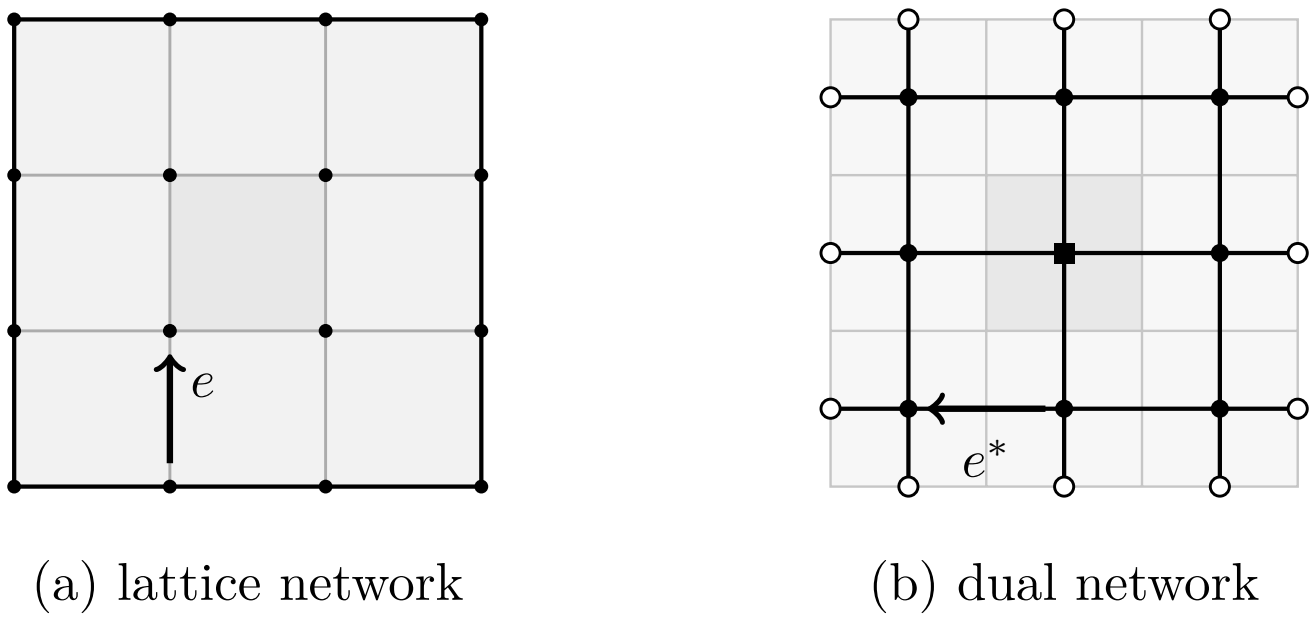
\begin{figure}[htbp]
	\centering
	\begin{tikzpicture}[
		x=.62cm,y=.62cm,
		every node/.style={font=\small},
		dual/.style={draw=black,line width=.55pt}
		]
		
		\fill[black!3] (0,0) rectangle (9,9);
		\fill[gray!18] (3,3) rectangle (6,6);
		
		\foreach \x/\y in {
			1/1,4/1,7/1,1/4,7/4,1/7,4/7,7/7
		}{
			\fill[gray!18] (\x,\y) rectangle (\x+1,\y+1);
		}
		
		\foreach \t in {0,1,2,3,6,7,8,9}{
			\draw[gray!55,line width=.4pt]
			(\t,0)--(\t,9);
		}
		
		\foreach \t in {4,5}{
			\draw[gray!55,line width=.4pt]
			(\t,0)--(\t,3);
			\draw[gray!55,line width=.4pt]
			(\t,6)--(\t,9);
		}
		
		\foreach \t in {0,1,2,3,6,7,8,9}{
			\draw[gray!55,line width=.4pt]
			(0,\t)--(9,\t);
		}
		
		\foreach \t in {4,5}{
			\draw[gray!55,line width=.4pt]
			(0,\t)--(3,\t);
			\draw[gray!55,line width=.4pt]
			(6,\t)--(9,\t);
		}

		\foreach \X/\Y in {
			0/0,3/0,6/0,
			0/3,6/3,
			0/6,3/6,6/6
		}{
			\draw[dual]
			(\X+.5,\Y+.5)--(\X+1.5,\Y+.5)
			--(\X+2.5,\Y+.5)
			--(\X+2.5,\Y+1.5)
			--(\X+2.5,\Y+2.5)
			--(\X+1.5,\Y+2.5)
			--(\X+.5,\Y+2.5)
			--(\X+.5,\Y+1.5)--cycle;
			
			\draw[dual]
			(\X+1.5,\Y+.5)--(\X+1.5,\Y+1.5)
			(\X+1.5,\Y+2.5)--(\X+1.5,\Y+1.5)
			(\X+.5,\Y+1.5)--(\X+1.5,\Y+1.5)
			(\X+2.5,\Y+1.5)--(\X+1.5,\Y+1.5);
		}
		
		\foreach \y in {.5,1.5,2.5,6.5,7.5,8.5}{
			\draw[dual]
			(2.5,\y)--(3.5,\y)
			(5.5,\y)--(6.5,\y);
		}
		
		\foreach \x in {.5,1.5,2.5,6.5,7.5,8.5}{
			\draw[dual]
			(\x,2.5)--(\x,3.5)
			(\x,5.5)--(\x,6.5);
		}
		
		\foreach \x in {3.5,4.5,5.5}{
			\draw[dual]
			(\x,2.5)--(\x,3)--(4.5,4.5);
			
			\draw[dual]
			(\x,6.5)--(\x,6)--(4.5,4.5);
		}
		
		\foreach \y in {3.5,4.5,5.5}{
			\draw[dual]
			(2.5,\y)--(3,\y)--(4.5,4.5);
			
			\draw[dual]
			(6.5,\y)--(6,\y)--(4.5,4.5);
		}
		
		\foreach \t in {.5,1.5,...,8.5}{
			\draw[dual]
			(\t,.5)--(\t,0)
			(\t,8.5)--(\t,9)
			(.5,\t)--(0,\t)
			(8.5,\t)--(9,\t);
		}
		
		\foreach \X/\Y in {
			0/0,3/0,6/0,
			0/3,6/3,
			0/6,3/6,6/6
		}{
			\foreach \x/\y in {
				.5/.5,1.5/.5,2.5/.5,
				2.5/1.5,2.5/2.5,1.5/2.5,
				.5/2.5,.5/1.5
			}{
				\fill[black] (\X+\x,\Y+\y) circle (1.15pt);
			}
		}
		
		\fill[black] (4.5,4.5)
		++(-.07,-.07) rectangle ++(.14,.14);
		
		\foreach \x/\y in {
			1.5/1.5,4.5/1.5,7.5/1.5,
			1.5/4.5,7.5/4.5,
			1.5/7.5,4.5/7.5,7.5/7.5
		}{
			\fill[black] (\x,\y)
			++(-.055,-.055) rectangle ++(.11,.11);
		}
		
		\foreach \t in {.5,1.5,...,8.5}{
			\draw[fill=white,line width=.55pt]
			(\t,0) circle (1.8pt)
			(\t,9) circle (1.8pt)
			(0,\t) circle (1.8pt)
			(9,\t) circle (1.8pt);
		}
		
	\end{tikzpicture}
	
	\caption{The dual network at level \(2\).
		The gray lines are the primal edges, and the black
		lines are the dual edges. Black dots are the centres
		of retained squares, black squares are the centres
		of holes, and open circles are the boundary midpoints.}
	
	\label{fig:dual-network-level-two}
\end{figure}
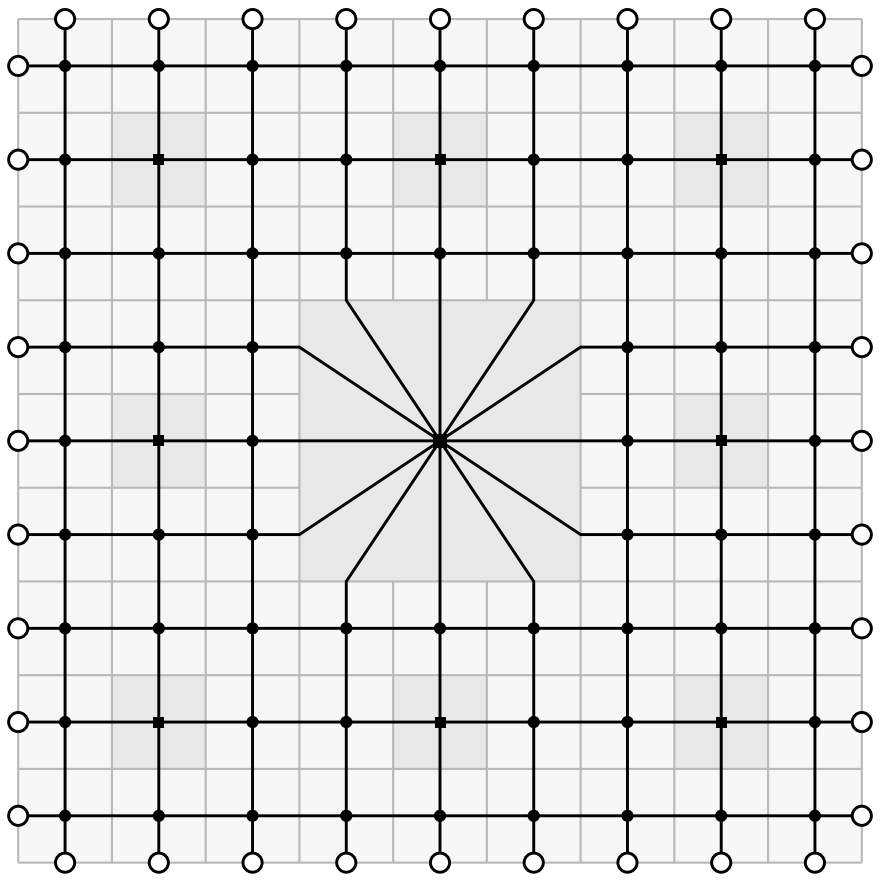

We now establish two identities that will be used
throughout the paper. The first is a \textit{discrete
Stokes formula}, while the second is a \textit{discrete
integration-by-parts formula}.

\begin{proposition}\label{prop:discrete-stokes}
For \(f:V(G_n)\to\R\) and \(g^*:V(G_n^*)\to\R\), we have
\begin{equation}\label{eq:pair-bound}
 \sum_{e\in E_n^{1/2}}\Delta_e f\,\Delta_{e^*}g^*
 =-\sum_{\substack{e\in E_n^{1/2}\\e\subset\partial Q^{(0)}}}g^*(m_e)\Delta_e f .
\end{equation}
Here the right-hand sum uses the counterclockwise orientation of $e$.
\end{proposition}

\begin{proposition}\label{prop:discrete-ibp}
For functions \(f,g\) on the vertices of a finite
\(s\)-network \(G\) with edge weights $(\omega_e)_{e\in E(G)}$,
\begin{equation}\label{eq:current-pairing}
 \sum_{v\in V(G)}g(v)\Lambda_f(v)=\sum_{e\in E(G)^{1/2}}\omega_e J_s(\Delta_e f)\Delta_e g .
\end{equation}
We call the common value in \eqref{eq:current-pairing} the \textit{crossing $s$-energy} of $(f,g)$, written as $E_s(f;g)$, which is linear in the second coordinate.
\end{proposition}

\begin{proof}[Proof of Propositions~\ref{prop:discrete-stokes} and~\ref{prop:discrete-ibp}]
Since \((\bar e)_*^+=e_*^-\) and \(\Delta_{\bar e}f=-\Delta_e f\),
\begin{align*}
\sum_{e\in E_n^{1/2}}\Delta_e f\,\Delta_{e^*}g^*
&=\sum_{e\in E_n}g^*(e_*^+)\Delta_e f\\
&=\sum_{S\in\mathcal Q_n\cup\mathcal J_n}
  g^*(v_S^*)\underbrace{\sum_{e\subset\partial S}\Delta_e f}_{=0}
  -\sum_{e\subset\partial Q^{(0)}}g^*(m_e)\Delta_e f,
\end{align*}
where the sums over \(\partial S\) and \(\partial Q^{(0)}\) are taken counterclockwise.
Similarly, since \(\omega_{\bar e}=\omega_e\) and
\(J_s(\Delta_{\bar e}f)=-J_s(\Delta_e f)\),
\begin{align*}
\sum_{v\in V(G)}g(v)\Lambda_f(v)
&=-\sum_{e\in E(G)}g(e^-)\,\omega_e J_s(\Delta_e f)\\
&=\sum_{e\in E(G)^{1/2}}\omega_e J_s(\Delta_e f)
  \underbrace{\bigl(g(e^+)-g(e^-)\bigr)}_{=\Delta_e g}.
\end{align*}
The two calculations amount to summation by parts on \(G_n^*\) and \(G\),
respectively (see Kwapisz~\cite[(2.2)]{Kwap}).
\end{proof}

We end this subsection by introducing two potential functions used throughout the paper.

\begin{definition}[Unit potential]
	Define
	\[
	u_n=\operatorname*{arg\,min}
	\{E_p(u):u:V(G_n)\to\R,\ 
	u(v)=x(v)\ \text{whenever }x(v)\in\{0,1\}\}.
	\]
	Then \(u_n\) is \(p\)-harmonic on
	\(V(G_n)\setminus (I_2(Q^{(0)})\cup I_4(Q^{(0)}))\)
	and therefore, by the maximum principle,
	\(0\le u_n\le1\).
	We call \(u_n\) the \textit{unit potential} between
	\(I_2(Q^{(0)})\) and \(I_4(Q^{(0)})\) on
	\((G_n,E_p)\).
	
	Set \(C_n:=E_p(u_n)\).
	We call \(C_n\) the corresponding \textit{capacity}.
\end{definition}
	Under the rotation
	\(\rho(x,y)=(1-y,x)\), our network agrees with
	the one considered by Kwapisz in \cite[\S1.4]{Kwap},
	except that we also include the edges on \(x=0,1\).
	These additional edges contribute zero to the energy,
	since \(u_n\) is constant on them. Since
	\(r(e)=1/c_e\), \cite[Proposition~2.3]{Kwap}
	gives that \(C_n\) is the reciprocal of the
	corresponding \(p\)-resistance.
	
	Since \(p=\dim_{\mathrm{ARC}}(K,d)\), Theorem~1.2
	and Corollary~1.4 of \cite{Kwap} imply
	\begin{equation}\label{eq:critical-capacity}
		0<\inf_{n\ge0}C_n\le\sup_{n\ge0}C_n<\infty.
	\end{equation}

For \(A\subset\R^2\), write \(\mathcal M(A)=\{m_e:e\in E_n^{1/2},\ m_e\in A\}\). 
	The following lemma is a form of the duality result
	in \cite[Proposition~2.5]{Kwap}.
	We give a proof for our networks.

\begin{lemma}[The dual potential]\label{lem:conjugate-stream}
There is a unique \(u_n^*:V(G_n^*)\to\R\) with \(u_n^*=0\) on \(\mathcal M(I_1(Q^{(0)}))\) and \(u_n^*=C_n\) on \(\mathcal M(I_3(Q^{(0)}))\) such that for every $e\in E_n$ the following equations hold.
\begin{align}
 \Delta_{e^*} u_n^*&=c_eJ_p(\Delta_e u_n),\label{eq:dual}\\
 \Delta_e u_n&=c_{e^*}J_q(\Delta_{e^*} u_n^*),\label{eq:inverse-ohm}\\
 c_{e^*}|\Delta_{e^*} u_n^*|^q&=c_e|\Delta_e u_n|^p. \label{eq:edge-energy}
\end{align}
Moreover,
\begin{equation}\label{(2.8)}
 u_n^*(m_e)=u_n^*(v_{Q^{(n)}}^*)
 \quad(e\subset\partial Q^{(n)}\cap(\{x=0\}\cup\{x=1\})).
\end{equation}
The function \(u_n^*\) is \(q\)-harmonic on
\(V(G_n^*)\setminus\mathcal M(I_1(Q^{(0)})\cup I_3(Q^{(0)}))\) with respect to $E_q^{*}$. Thus by the maximum principle, \(0\le u_n^*\le C_n\).
\end{lemma}

\begin{proof}
We first construct $u_n^*$. Fix \(m_{e_0}\in\mathcal M(I_1(Q^{(0)}))\) and define $u_n^*(m_{e_0})=0$. To define $u_n^*(v^*)$ for $v^*\in V(G_n^*)$, choose an arbitrary oriented path \(\gamma\)
in \(G_n^*\) from \(m_{e_0}\) to \(v^*\),
orienting each corresponding primal edge so that
its dual edge follows \(\gamma\). Set $u_n^*(v^*)=\sum_{e^*\in\gamma} c_eJ_p(\Delta_e u_n)$.

To show this construction is well-defined, we only need to show that for each counterclockwise oriented simple cycle \(\pi^*\) on $G_n^*$, we have $\sum_{e^*\in\pi^*}c_eJ_p(\Delta_e u_n)=0$.
\begingroup
Orient each \(e\) so that \(e^*\) follows \(\pi^*\).
\endgroup
Set \(V_{\pi^*}=V(G_n)\cap\operatorname{int}(\pi^*)\),
where \(\operatorname{int}(\pi^*)\) denotes the bounded component of
\(\R^2\setminus\pi^*\). 
	No outer boundary midpoint can belong to
	\(\pi^*\), since each has degree one in \(G_n^*\).
	Hence every vertex \(v\) in \(V_{\pi^*}\) satisfies
	\(0<x(v)<1\). Since \(u_n\) is \(p\)-harmonic
	at these vertices, we obtain
\[
 \sum_{e^*\in\pi^*}c_eJ_p(\Delta_e u_n)
 =\sum_{\substack{e\in E_n\\e^-\in V_{\pi^*},\,e^+\notin V_{\pi^*}}}
 c_eJ_p(\Delta_e u_n)
 =-\sum_{v\in V_{\pi^*}}\Lambda_{u_n}(v)=0 .
\]
	Any closed walk can be decomposed into simple
	cycles and pairs of an edge and its reverse.
	The sum along each simple cycle is zero by
	the preceding calculation, and the two terms
	in each pair cancel. Hence the path integral
	does not depend on the chosen path.
\eqref{eq:dual} follows directly from the construction.

Now we check the values of $u_n^*$ on \(\mathcal{M}(I_1(Q^{(0)}))\) and \(\mathcal{M}(I_3(Q^{(0)}))\). When \(n\ge1\), choose $v\in I_i(Q^{(0)})\cap V(G_n)\cap\{0<x<1\}$ for $i=1,3$. View $\partial Q^{(0)}$ as a counterclockwise cycle in $G_n$. Let $e_-$ and $e_+$ be the edges entering and leaving $v$, respectively.
By \eqref{eq:current-pairing}, \eqref{eq:dual} and \eqref{eq:pair-bound},
\[
 \begin{aligned}
 0=\Lambda_{u_n}(v)
 &=\sum_{e\in E_n^{1/2}}\Delta_e \mathbf1_{\{v\}}\Delta_{e^*} u_n^*\\
 &=-\sum_{e\subset\partial Q^{(0)}}u_n^*(m_e)\Delta_e \mathbf1_{\{v\}}
 =u_n^*(m_{e_+})-u_n^*(m_{e_-}).
 \end{aligned}
\]
Thus $u_n^*$ is constant on \(\mathcal{M}(I_i(Q^{(0)}))\), $i=1,3$. This also holds for \(n=0\), when each set is a singleton. In particular, $u_n^*\equiv 0$ on \(\mathcal{M}(I_1(Q^{(0)}))\) by the construction.
Fix $e'\in E(G_n)$ such that \(e'\subset I_3(Q^{(0)})\).
Note that \(\Delta_e u_n=0\) on the vertical sides. 
	The counterclockwise orientation traverses
	\(I_3(Q^{(0)})\) from right to left. Since
	\(u_n=1\) on the right side and \(u_n=0\)
	on the left side, we have
	$
	\sum_{e\subset I_3(Q^{(0)})}\Delta_eu_n=-1.
	$
Hence
\[
 \begin{aligned}
 C_n&=\sum_{e\in E_n^{1/2}} c_e|\Delta_e u_n|^p
     =\sum_{e\in E_n^{1/2}}\Delta_e u_n\,\Delta_{e^*}u_n^*\\
    &=-\sum_{e\subset\partial Q^{(0)}}u_n^*(m_e)\Delta_e u_n\\
    &=-u_n^*(m_{e'})\sum_{e\subset I_3(Q^{(0)})}\Delta_e u_n
     =u_n^*(m_{e'}).
 \end{aligned}
\]

For $e\in E_n$ with \(e\subset I_i(Q^{(0)})\), $i=2,4$, we have \(\Delta_e u_n=0\), so \eqref{eq:dual} gives \(u_n^*(m_e)=u_n^*(v_{Q^{(n)}}^*)\). Here \(e\subset\partial Q^{(n)}\) for \(Q^{(n)}\in\mathcal Q_n\). This checks \eqref{(2.8)}.

Now we check \eqref{eq:inverse-ohm} and \eqref{eq:edge-energy}.
For \(t\in\R\), note that \(J_q(J_p(t))=t\), and \((p-1)q=p\). Hence
\[
 \begin{aligned}
 c_{e^*}J_q(c_eJ_p(t))&=c_e^{1-q}c_e^{q-1}J_q(J_p(t))=t,\\
 c_{e^*}|c_eJ_p(t)|^q&=c_e^{1-q}c_e^q |t|^{(p-1)q}=c_e|t|^p .
 \end{aligned}
\]
Apply these identities to \(t=\Delta_e u_n\) to obtain \eqref{eq:inverse-ohm} and \eqref{eq:edge-energy}.

It remains to check that \(u_n^*\) is \(q\)-harmonic on
\(V(G_n^*)\setminus\mathcal M(I_1(Q^{(0)})\cup I_3(Q^{(0)}))\) with respect to $E_q^{*}$. For \(v^*\in V(G_n^*)\setminus
\mathcal M(I_1(Q^{(0)})\cup I_3(Q^{(0)}))\),
there are two cases. First, suppose that $v^*=v^*_{Q^{(n)}}$ for some $Q^{(n)}\in\mathcal{Q}_n$ or $v^*=v_J^*$ for some $J\in\mathcal J_n$. In this case, let \(v_0,\ldots,v_k=v_0\) be the vertices of \(G_n\) on \(\partial Q^{(n)}\) or \(\partial J\) in counterclockwise order.
Then \eqref{eq:inverse-ohm} gives
\[
 \Lambda^*_{u_n^*}(v^*)
 =\sum_{e:\,e_*^+=v^*}c_{e^*}J_q(\Delta_{e^*}u_n^*)
 =\sum_{i=1}^{k}[u_n(v_i)-u_n(v_{i-1})]=0 .
\]
In the second case, \(v^*=m_e\) with \(e\in E_n\) on $x=i,\>i=0,1$. In this case, \(\Lambda^*_{u_n^*}(m_e)=0\) follows directly from \eqref{(2.8)}.

	Finally, if \(\widetilde u_n^*\) is another
	function satisfying \eqref{eq:dual} with the same boundary data, then
	$
	\Delta_{e^*}(u_n^*-\widetilde u_n^*)=0
	$
	for every dual edge \(e^*\). Since \(G_n^*\)
	is connected, the difference is constant.
	Both functions vanish on
	\(\mathcal M(I_1(Q^{(0)}))\), so they coincide.
\end{proof}
	\begin{samepage}
	We give two consequences of
	the midpoint convention in \eqref{eq:dual-midpoint-reading}.
 For \(Q^{(n)}\in \mathcal{Q}_n\) and a side $e\in E_n$ with \(e\subset\partial Q^{(n)}\), \eqref{eq:dual} yields 
\begin{equation}\label{eq:affine-edge}
 |u_n^*(v_{Q^{(n)}}^*)-u_n^*(m_e)|=|\Delta_e u_n|^{p-1}.
\end{equation}
Since \((p-1)q=p\), the \(q\)-th power of the left side is \(|\Delta_e u_n|^p\).

Using \(c_{e^*}=c_e^{1-q}\), we also obtain
\begin{equation}\label{eq:dual-edge-share}
 c_{e^*}|\Delta_{e^*} h^*|^q=c_e|h^*(v_{Q^{(n)}}^*)-h^*(m_e)|^q, \quad \forall h^*:V(G_n^*)\to \mathbb R.
\end{equation}
	\end{samepage}

\subsection{Cutoff functions on \texorpdfstring{\(G_n^*\)}{Gₙ*}}\label{sec:dual-in-square}

	In this subsection, we construct cutoff functions
	on \(G_n^*\). We first define the local networks
	associated with retained squares.
Write \(\mathcal A'=\bigcup_{n\ge0}\mathcal A^n\) for the set of finite words over \(\mathcal A\), and \(\alpha\beta\) for the concatenation of two words \(\alpha,\beta\in\mathcal A'\).
\begin{definition}\label{def:reference-dual}
Fix \(n\in\mathbb Z_+\). We consider local versions of $(G_n,E_p)$ and $(G_n^*,E_q^*)$.

For \(\alpha\in\mathcal A'\) with \(|\alpha|\le n\), put \(m=n-|\alpha|\) and define
\(G_{Q_\alpha}=F_\alpha(G_{m})\) and \(G_{Q_\alpha}^*=F_\alpha(G_{m}^*)\),
with the edge weights of \(G_m\) and \(G_m^*\), respectively.

For \(u:V(G_n)\to\R\) and \(h^*:V(G_n^*)\to\R\), define
\begin{equation}\label{eq:energy-in-square}
 \begin{aligned}
 E_p^{Q_\alpha}(u)
 &=E_p^{(m)}(u\circ F_\alpha)
 =\sum_{\beta\in\mathcal A^m}\sum_{\substack{e\in E_n^{1/2}\\e\subset\partial Q_{\alpha\beta}^{(n)}}}|\Delta_e u|^p,\\
 E_q^{*,Q_\alpha}(h^*)
 &=E_q^{*,(m)}(h^*\circ F_\alpha)
 =\sum_{\beta\in\mathcal A^m}\sum_{\substack{e\in E_n^{1/2}\\e\subset\partial Q_{\alpha\beta}^{(n)}}}|h^*(v_{Q_{\alpha\beta}^{(n)}}^*)-h^*(m_e)|^q .
 \end{aligned}
\end{equation}
\eqref{eq:energy-in-square} is also valid for $u:V(G_{Q_\alpha})\to \mathbb R$ and $h^*:V(G^*_{Q_\alpha})\to \mathbb R$.
For a function defined on \(G_n^*\), its values at additional boundary midpoints of
\(G_{Q_\alpha}^*\) are understood through \eqref{eq:dual-midpoint-reading}.
In both cases, the last equality in \eqref{eq:energy-in-square} follows from
\eqref{eq:dual-edge-share} at level \(m\).


\end{definition}

\begin{remark}
    We write $E_p=E_p^{Q_\alpha}$ and $E^*_q=E^{*,Q_\alpha}_q$ for simplicity when there is no confusion.
\end{remark}


For \(|\alpha|\le n\), on \(G_{Q_\alpha}^*\) set
\[
 h_{0,\alpha}^*=\frac{u_{n-|\alpha|}^*\circ F_\alpha^{-1}}{C_{n-|\alpha|}}.
\]
By Lemma~\ref{lem:conjugate-stream}, \(h^*_{0,\alpha}=0\) on \(\mathcal M(I_1(Q_\alpha))\), while \(h^*_{0,\alpha}=1\) on \(\mathcal M(I_3(Q_\alpha))\). 
Using \eqref{eq:edge-energy} and \eqref{eq:critical-capacity}, we have
\begin{equation}\label{eq:dual-square-energy}
E_q^{*,Q_\alpha}(h_{0,\alpha}^*)=C_{n-|\alpha|}^{-q} E_p(u_{n-|\alpha|})=C_{n-|\alpha|}^{1-q}\asymp1.
\end{equation}

Let $h_{1,\alpha}^*=h^*_{0,\alpha}\circ r_{\alpha\perp}$, where $r_{\alpha\perp}$ is the $\pi/2$ counterclockwise rotation with respect to the center of $Q_\alpha$. Then \(h^*_{1,\alpha}=0\) on \(\mathcal M(I_4(Q_\alpha))\), while \(h^*_{1,\alpha}=1\) on \(\mathcal M(I_2(Q_\alpha))\). Moreover, we also know $E_q^{*,Q_\alpha}(h^*_{1,\alpha})=E_q^{*,Q_\alpha}(h^*_{0,\alpha})\asymp1$ by symmetry.


For the rest of this subsection, we focus on the construction of cutoff functions.
Fix \(r=3^{-k}\) with \(k\in\{0,\ldots,n\}\).

\begin{definition}[Labelling rule]\label{def 2.5}
Choose any \(V_0\subset r\mathbb Z^2\) and set
\[
 V_1=V_0\cup\!\!\bigcup_{\substack{v_J^*\in V(G_n^*),\ \ell(J)\ge r\\
                                V_0\cap\partial J\ne\varnothing}}
                              (\partial J\cap r\mathbb Z^2).
\]
Assign each \(v\in r\mathbb Z^2\) the label \(\mathbf1_{V_1}(v)\).
\end{definition}

Since distinct holes have disjoint boundaries, the label is constant on
\(\partial J\cap r\mathbb Z^2\) for every hole \(J\) with
\(v_J^*\in V(G_n^*)\) and \(\ell(J)\ge r\).
The following figure illustrates the construction.

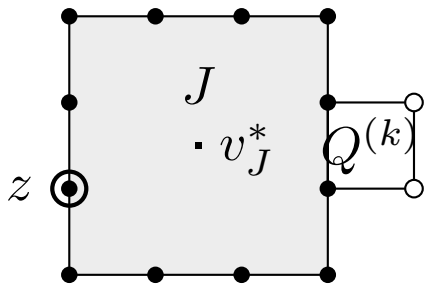
\[
\begin{gathered}
\begin{tikzpicture}[x=.57cm,y=.57cm,baseline=(current bounding box.center),every node/.style={font=\small}]
  \fill[black!7] (0,0) rectangle (3,3);
  \draw (0,0) rectangle (3,3) (3,1) rectangle (4,2);
  \node at (1.5,2.2) {\(J\)};
  \fill (1.46,1.46) rectangle (1.54,1.54);
  \node[right] at (1.5,1.46) {\(v_J^*\)};
  \node at (3.5,1.5) {\(Q^{(k)}\)};
  \foreach \i in {0,1,2,3} {\fill (\i,0) circle (1.55pt) (\i,3) circle (1.55pt);}
  \foreach \i in {1,2} {\fill (0,\i) circle (1.55pt) (3,\i) circle (1.55pt);}
  \draw[thick] (0,1) circle (3.2pt);
  \node[left=3pt] at (0,1) {\(z\)};
  \draw[fill=white] (4,1) circle (1.65pt) (4,2) circle (1.65pt);
\end{tikzpicture}
\end{gathered}
\qquad
\begin{gathered}
 \ell(J)=3r,\qquad \ell(Q^{(k)})=r,\\
 V_0=\{z\} ,\qquad V_1=\partial J\cap r\mathbb Z^2.
\end{gathered}
\]

\begin{lemma}[A cutoff function induced by the labels]\label{lem:square-cutoffs}
Let \(r=3^{-k}\) be fixed as above. Let $V_0$ and $V_1$ be chosen as in Definition \ref{def 2.5}. Then there is a function \(\chi^*:V(G_n^*)\to[0,1]\) such that the following hold. If the four vertices of a retained square \(Q^{(k)}\) of side \(r\) all have label \(b\), then \(\chi^*=b\) on \(V(G_n^*)\cap Q^{(k)}\). For each \(v_J^*\in V(G_n^*)\) with \(\ell(J)\ge r\), \(\chi^*(v_J^*)\) is the common label on \(\partial J\cap r\mathbb Z^2\). Moreover,
\[
 E_q^*(\chi^*){}=\sum_{e^*\in E_n^{*,1/2}} c_{e^*}|\Delta_{e^*}\chi^*|^q
 \le C\,\#\{Q\in\mathcal Q_k:0<\#(Q\cap V_1)<4\},
\]
where \(C>0\) is a constant independent of \(n,r,V_0\).

\end{lemma}

\begin{proof}
We construct $\chi^*$ first inside each level \(k\) retained square $Q_{\alpha}^{(k)}\in\mathcal{Q}_k$.
Put \(a_i=\mathbf1_{V_1}(v_i(Q^{(k)}))\), \(1\le i\le4\).
By \eqref{eq:dual-square-energy}, the construction of $h^*_{1,\alpha}$, and the maximum principle, we have \(0\le h_{0,\alpha}^*,h_{1,\alpha}^*\le1\) and \(E_q^*(h_{0,\alpha}^*),E_q^*(h_{1,\alpha}^*)\le C\).
The following construction is inspired by the spirit of
Cao and Qiu~\cite[Section~4.2, Step~b.3]{CQ}. Set
\[
 \chi_{Q_{\alpha}^{(k)}}^*=(1-h_{1,\alpha}^*)\big[(1-h_{0,\alpha}^*)a_1+h_{0,\alpha}^*a_4\big]
                  +h_{1,\alpha}^*\big[(1-h_{0,\alpha}^*)a_2+h_{0,\alpha}^*a_3\big].
\]
It is easy to see the following three facts.
\[
 \begin{gathered}
 0\le \chi^*_{Q_\alpha^{(k)}}\le 1,\\
 |\Delta_{e^*}\chi_{Q_\alpha^{(k)}}^*|\le|\Delta_{e^*}h_{0,\alpha}^*|+|\Delta_{e^*}h_{1,\alpha}^*|,\\
 E_q^*(\chi_{Q_\alpha^{(k)}}^*)\le 2^{q-1}\bigl(E_q^*(h_{0,\alpha}^*)+E_q^*(h_{1,\alpha}^*)\bigr)\le C .
 \end{gathered}
\]
Here the third inequality follows from the second and the definition of $E_q^*$.
If \(a_1=a_2=a_3=a_4=b\), both brackets equal \(b\) and \(\chi_{Q^{(k)}}^*\equiv b\).

Now we check the gluing of all $\chi^*_{Q^{(k)}}$. Suppose that \(Q_\alpha^{(k)},Q_\beta^{(k)}\in\mathcal Q_k\) share a vertical side $I$. 
By symmetry, we have $h^*_{0,\alpha}|_{\mathcal M(I)}=h^*_{0,\beta}|_{\mathcal M(I)}$.
Let \(a'_0,a'_1\) be the two labels on the lower and upper vertices of $I$, respectively. Then
\[
 \chi_{Q_{\alpha}^{(k)}}^*(m_e)=(1-h_{0,\alpha}^*(m_e))a'_0+h_{0,\alpha}^*(m_e)a'_1=\chi_{Q_\beta^{(k)}}^*(m_e),
\]
where $m_e\in \mathcal{M}(I)$.
On a horizontal side, use \(h_{1,\alpha}^*\) and \(h_{1,\beta}^*\) in the same way.

At each remaining hole center \(v_J^*\) with \(\ell(J)\ge r\), let \(\chi^*(v_J^*)\) be the common label on \(\partial J\cap r\mathbb Z^2\). Then
\begin{equation}\label{eq 2.13}
\chi_{Q^{(k)}}^*(m_e)=\chi^*(v_J^*), \quad m_e\in \mathcal{M}(\partial J)\cap Q^{(k)}
\end{equation}
by the construction.

Set \(\chi^*=\chi_Q^*\) on \(V(G_n^*)\cap Q\) for each \(Q\in\mathcal Q_k\).
Note that the common local midpoint values on shared sides need not equal the averages
in \eqref{eq:dual-midpoint-reading}.

It remains to estimate the energy of $\chi^*$.
Let \(Q^{(k)},Q'^{(k)}\in\mathcal{Q}_k\) be distinct adjacent retained squares, and let \(Q^{(n)}\subset Q^{(k)}\), \(Q'^{(n)}\subset Q'^{(k)}\) be level $n$ retained squares with common side \(e\). Since \(\chi_{Q^{(k)}}^*(m_e)=\chi_{Q'^{(k)}}^*(m_e)\), Jensen's inequality gives
\[
 \begin{aligned}
  2^{1-q}|\chi^*(v_{Q^{(n)}}^*)-\chi^*(v_{Q'^{(n)}}^*)|^q
  &\le |\chi_{Q^{(k)}}^*(v_{Q^{(n)}}^*)-\chi_{Q^{(k)}}^*(m_e)|^q\\
  &\quad+|\chi_{Q'^{(k)}}^*(v_{Q'^{(n)}}^*)-\chi_{Q'^{(k)}}^*(m_e)|^q .
 \end{aligned}
\]
Thus, by this and \eqref{eq 2.13},
\begin{align*}
 E_q^*(\chi^*)&\le \sum_{Q\in\mathcal Q_k} E_q^{*,Q}(\chi_Q^*)\\
 &\le C\,\#\{Q\in\mathcal Q_k:0<\#(Q\cap V_1)<4\},
\end{align*}
since four equal labels induce zero energy.

\end{proof}

\subsection{Paths from level sets and an oscillation estimate}

	In this subsection, we use the level sets of the
	potentials to construct paths in the two networks.
	We also obtain an oscillation estimate for functions
	on the dual network. These results will be used
	in the following sections. We begin with a simple
	identity.

\begin{proposition}\label{prop:level-count}
Let \(s_0,\ldots,s_k=s_0\) be real numbers and \(t\notin\{s_0,\ldots,s_k\}\). Then
\begin{equation}\label{eq:level-count}
 \#\{i:s_{i-1}<t<s_i\}-\#\{i:s_i<t<s_{i-1}\}=0.
\end{equation}
\end{proposition}

\begin{proof}
Note that
\begin{align*}
 \#\{i:s_{i-1}<t<s_i\}-\#\{i:s_i<t<s_{i-1}\}
 &=\sum_{i=1}^k(\mathbf1_{\{s_i>t\}}-\mathbf1_{\{s_{i-1}>t\}})\\
 &=\mathbf1_{\{s_k>t\}}-\mathbf1_{\{s_0>t\}}=0.
 \end{align*}
\end{proof}

\begin{lemma}\label{lem:threshold-path}
For \(t\in(0,1)\setminus u_n(V(G_n))\), the edges
\[
 \{e^*:e\in E_n^{1/2},\ (u_n(e^-)-t)(u_n(e^+)-t)<0\}
\]
form a simple path on $G_n^*$ from \(\mathcal M(I_1(Q^{(0)}))\) to \(\mathcal M(I_3(Q^{(0)}))\). Moreover, along this path, \(u_n^*\) is strictly increasing.
\end{lemma}

\begin{proof}
Orient the selected edges so that \(u_n(e^-)<t<u_n(e^+)\). By \eqref{eq:dual}, \(u_n^*(e_*^+)>u_n^*(e_*^-)\). 

Note that on the counterclockwise boundary of each $Q^{(n)}\in \mathcal{Q}_n$ or $J\in\mathcal J_n$, a step from \(u_n<t\) to \(u_n>t\) gives a selected edge \(e^*\) into its center. A step from \(u_n>t\) to \(u_n<t\) gives one out of the center. By Proposition~\ref{prop:level-count}, these counts are equal.

Traverse \(I_1(Q^{(0)})\) from left to right and select the edge $e_0\in E_n$ as the first edge on $I_1(Q^{(0)})$ such that \(u_n(e^-)<t<u_n(e^+)\). Start from $e^*_0$ and then follow adjacent selected dual edges
in their prescribed directions. By the argument in the preceding paragraph, the path can
continue at every interior vertex. Since \(u_n^*\) increases strictly along the
path, the path is simple and cannot return to \(\mathcal M(I_1(Q^{(0)}))\),
where \(u_n^*=0\) by Lemma~\ref{lem:conjugate-stream}.
No selected dual edge meets either vertical side, since \(\Delta_e u_n=0\)
for every edge \(e\) on \(x=0\) or \(x=1\).
As \(G_n^*\) is finite, the path must end on \(\mathcal M(I_3(Q^{(0)}))\).

It remains to show that the path uses all selected edges. Set \(g=\mathbf1_{\{u_n>t\}}\). For a selected \(e\), \(\Delta_e g\) is the sign of \(\Delta_e u_n\). On the other edges \(\Delta_e g=0\). 
	Since \(g=u_n\) on \(x=0,1\) and
	\(\Lambda_{u_n}(v)=0\) whenever \(0<x(v)<1\),
	\eqref{eq:dual} and \eqref{eq:current-pairing}
	give
\[
 \begin{aligned}
 \sum_{\substack{e\in E_n^{1/2}\\e^*\text{ selected}}}|\Delta_{e^*}u_n^*|
 &=\sum_{e\in E_n^{1/2}}\Delta_e g\,c_eJ_p(\Delta_e u_n)\\
 &=\sum_{v\in V(G_n)}g(v)\Lambda_{u_n}(v)\\
 &=\sum_{v\in V(G_n)}u_n(v)\Lambda_{u_n}(v)=C_n .
 \end{aligned}
\]
	The path starts on \(\mathcal M(I_1(Q^{(0)}))\),
	where \(u_n^*=0\), and terminates on
	\(\mathcal M(I_3(Q^{(0)}))\), where \(u_n^*=C_n\).
	Hence the sum of the increments along the path
	is \(C_n\). Since the sum over all selected edges
	is also \(C_n\), and every selected increment
	is positive, every selected edge belongs to
	this path.
\end{proof}

\begin{lemma}\label{lem:dual-contour-osc}
Let \(h^*:V(G_n^*)\to\R\). Let \(G'^*\subset G_n^*\) be a nonempty connected subgraph, and \(V'\subset V(G_n)\cap\operatorname{int}Q^{(0)}\). For \(e\in\widehat E(V')\), let \(\ell_e\ge0\) be a weight. Let $L>0$.
Assume the following three conditions hold.

(C1)
\(
 e^*\in E(G'^*)\ \Longrightarrow\ e^-,e^+\in V'.
\)

(C2) 
 For every path \(\pi=(v_0,e_1,v_1,\ldots,e_k,v_k)\) with
\(
 v_0,\ldots,v_{k-1}\in V', \>v_k\notin V'
\)
and \(e_1^*\in E(G'^*)\), assume \(\sum_{i=1}^k\ell_{e_i}\ge L\).

(C3)
There exists \(f:V(G_n)\to\R\) such that
\[
 \Delta_{e^*} h^*\ne0\ \Longrightarrow\ \Delta_{e^*} h^*\,\Delta_e f>0
 \qquad(e\in E(G_n),\ e^-,e^+\in V').
\]
Then
\begin{equation}\label{eq:dual-contour-osc}
 L\,\osc_{V(G'^*)}h^*\le\sum_{e\in\widehat E(V')}\ell_e|\Delta_{e^*} h^*|.
\end{equation}
\end{lemma}

\begin{proof}
We may assume that \(h^*\) is nonconstant on \(V(G'^*)\),
since otherwise \eqref{eq:dual-contour-osc} is immediate.
For each \(e\in E(G_n)\), let \(I_e\) be the open interval between \(h^*(e_*^-)\) and \(h^*(e_*^+)\). Fix \(t\in \mathbb R\) strictly between the minimum and maximum of $h^*$ on \(V(G'^*)\), with \(t\notin h^*(V(G_n^*))\).

Now we select some edges in $E(G_n)$. Select \(e\) if \(t\in I_e\) and orient it so that \(\Delta_{e^*}h^*>0\).
By connectivity, there is a selected edge $e_0$ with \(e_0^*\in E(G'^*)\).
By (C1), \(e_0^-,e_0^+\in V'\).
Start a path $\pi$ from \(e_0\) and walk along selected edges. By the same argument as in the proof of Lemma \ref{lem:threshold-path}, we know this path can continue unless we reach $V(G_n)\setminus V'$.
By (C3), \(\Delta_e f>0\) on every selected edge with both endpoints
in \(V'\). Hence \(\pi\) cannot revisit a vertex and must leave the finite set \(V'\).


	Since the path satisfies the conditions in (C2),
	and every edge of \(\pi\) has at least one
	endpoint in \(V'\), while \(t\in I_e\) for
	every selected edge, we obtain
\[
L\le\sum_{e\in\pi}\ell_e\le
\sum_{e\in\widehat E(V')}\ell_e\mathbf1_{I_e}(t).
\]
	Integrating over \(t\) between the minimum
	and maximum of \(h^*\) on \(V(G'^*)\), we obtain
	\[
	L\osc_{V(G'^*)}h^*
	\le
	\sum_{e\in\widehat E(V')}
	\ell_e |I_e\cap(a,b)|
	\le
	\sum_{e\in\widehat E(V')}
	\ell_e|\Delta_{e^*}h^*|,
	\]
	where \(a\) and \(b\) denote these minimum
	and maximum values, respectively. Here we
	have used that the excluded set
	\(h^*(V(G_n^*))\) is finite and hence has
	Lebesgue measure zero.
	This proves \eqref{eq:dual-contour-osc}.
\end{proof}

\section{Local comparison of energy and measure}
\label{sec:tangent}

Let $n\in \mathbb Z_+ $. For a Borel set \(A\subset Q^{(0)}\), write \(\mu(A)=\mu(K\cap A)\) for simplicity. By \eqref{eq:affine-edge} and \eqref{eq:energy-in-square}, for \(|\alpha|\le n\),
\[
 \mathsf E_n(Q_\alpha):=E_p^{Q_\alpha}(u_n)=E_q^{*,Q_\alpha}(u_n^*).
\]

For each retained square \(Q_\alpha\) with \(|\alpha|\le n\), set
\[
 \lambda_\alpha=\frac{\mathsf E_n(Q_\alpha)}{\mu(Q_\alpha)}.
\]
For \(Q^{(k)}\in\mathcal{Q}_k\), \(k\le n\), set \(V(Q^{(k)}):=V(G_{Q^{(k)}})\) and
\(
 V^*(Q^{(k)}):=V(G^*_{Q^{(k)}})
\).
Use \eqref{eq:dual-midpoint-reading} to define values of \(u_n^*\) on \(V^*(Q^{(k)})\setminus V(G_n^*)\).

	Murugan and Shimizu \cite[Theorem~1.7]{MS}
	showed that $\mu$ is comparable to a $p$-energy
	measure. Here we work with local energies on
	finite networks. The following proposition gives
	the energy comparison and the oscillation
	estimates we need.

\begin{proposition}\label{prop:finite-cell-estimates}
Let \(M\ge0\) be an integer. Then for all sufficiently large \(n\), there is a word \(\alpha\in \mathcal{A}'\) 
with \(j=|\alpha|\le n-M\) and \(\mathsf E_n(Q_\alpha)>0\) such that
for every \(|\beta|\le M\),
\begin{gather}
 \tfrac12\lambda_\alpha\mu(Q_{\alpha\beta}^{(j+|\beta|)})\le\mathsf E_n(Q_{\alpha\beta}^{(j+|\beta|)})\le2\lambda_\alpha\mu(Q_{\alpha\beta}^{(j+|\beta|)}),
 \label{eq:finite-cell-energy}
\end{gather}
 Moreover,
 \begin{gather}
 \osc_{V(Q_{\alpha\beta})}u_n\le C(\lambda_\alpha\mu(Q_{\alpha\beta}))^{1/p},\label{eq 3.2}\\
 \osc_{V^*(Q_{\alpha\beta})}u_n^*\le C(\lambda_\alpha\mu(Q_{\alpha\beta}))^{1/q}.
 \label{eq:finite-cell-osc}
\end{gather}
Here \(C>0\) is a constant independent of \(M,n,\alpha\).
\end{proposition}

\subsection{Measure estimates for retained squares}

In this subsection, we gather some consequences of quasisymmetry and Ahlfors regularity. 
\begin{lemma}\label{lem:metric-cell-mass}
For every $\alpha\in \mathcal A'$,
\begin{equation}\label{eq:metric-cell-mass}
 \mu(\operatorname{int}Q_\alpha)\asymp\mu(Q_\alpha)\asymp\diam_\theta(K\cap Q_\alpha)^p.
\end{equation}
\end{lemma}

 
\begin{proof}
Let \(v_\alpha=F_\alpha(1/3,1/3)\).
Take \(y\in K\cap Q_\alpha\) with \(\theta(v_\alpha,y)\ge\tfrac12\diam_\theta(K\cap Q_\alpha)\).
For \(z\in K\setminus\operatorname{int}Q_\alpha\), we have \(d(v_\alpha,y)\le\sqrt2\,\ell(Q_\alpha)\) and \(d(v_\alpha,z)\ge\ell(Q_\alpha)/3\). By \eqref{eq:qs},
\[
 \theta(v_\alpha,z)\ge\frac{\diam_\theta(K\cap Q_\alpha)}{2\eta_{\rm QS}(3\sqrt2)}.
\]
Let
\[
 c=\min\{1/2,(2\eta_{\rm QS}(3\sqrt2))^{-1}\},
\]
then we have 
\[
 \begin{gathered}
  B_\theta(v_\alpha,c\diam_\theta(K\cap Q_\alpha))
  \subset K\cap\operatorname{int}Q_\alpha,\\
  K\cap\operatorname{int}Q_\alpha
  \subset K\cap Q_\alpha
  \subset B_\theta(v_\alpha,2\diam_\theta(K\cap Q_\alpha)).
 \end{gathered}
\]
Applying \eqref{eq:ball-mass} to these inclusions proves \eqref{eq:metric-cell-mass}.
\begingroup
If \(2\diam_\theta(K\cap Q_\alpha)>\diam_\theta K\), use \(\mu(Q_\alpha)\le\mu(K)\lesssim\diam_\theta(K\cap Q_\alpha)^p\) for the upper bound.
\endgroup
\end{proof}

\begin{lemma}\label{lem:cell-masses}
Let $\alpha,\alpha'\in \mathcal{A}'$.

(1) If \(\ell(Q_\alpha)=\ell(Q_{\alpha'})=r\) and \(d(Q_\alpha,Q_{\alpha'})\le Lr\), then \(\mu(Q_\alpha)\asymp_L\mu(Q_{\alpha'})\).

(2) \(\mu(\partial Q_\alpha)=0\). 

(3) There is \(0<\delta<1\) such that
\begin{equation}\label{eq:child-mass}
 \delta\mu(Q_\alpha)\le \mu(Q_{\alpha a})\le(1-\delta)\mu(Q_\alpha)
 \qquad(a\in\mathcal A).
\end{equation}

\end{lemma}

\begin{proof}

We first prove (1). Take the vertices \(x,y\) of a side of \(Q_\alpha\), so \(d(x,y)=r\). If \(z\in K\cap Q_{\alpha'}\), then \(d(x,z)\le(2\sqrt2+L)r\). Thus by \eqref{eq:qs},
\[
 \theta(x,z)\le\eta_{\rm QS}(L+2\sqrt2)\theta(x,y).
\]
Since \(\theta(z,z')\le\theta(z,x)+\theta(x,z')\),
\[
 \diam_\theta(K\cap Q_{\alpha'})
 \le 2\eta_{\rm QS}(L+2\sqrt2)\diam_\theta(K\cap Q_\alpha).
\]
Interchanging $\alpha,\alpha'$ and applying \eqref{eq:metric-cell-mass} yields (1).

Now we prove the first inequality in \eqref{eq:child-mass}.
Take \(x,y\) on a side of \(Q_{\alpha a}\), so \(d(x,y)=\ell(Q_\alpha)/3\). For \(z\in K\cap Q_\alpha\), \(d(x,z)\le 3\sqrt2\,d(x,y)\). \eqref{eq:qs} and the triangle inequality yield
\[
 \diam_\theta(K\cap Q_\alpha)
 \le 2\eta_{\rm QS}(3\sqrt2)\diam_\theta(K\cap Q_{\alpha a}).
\]
The first inequality in \eqref{eq:child-mass} then follows from \eqref{eq:metric-cell-mass}.

Next we check (2). For a side \(I\) of \(Q_\alpha\), put
\[
 B_k=\bigcup_{\substack{|\beta|=k\\Q_{\alpha\beta}\cap I\ne\varnothing}}
 Q_{\alpha\beta}, \quad k\ge 0.
\]
Then \(K\cap I\subset B_k\) and \(B_0=Q_\alpha\).
For each \(Q_{\alpha\beta}\) chosen in the definition of \(B_k\), choose \(b\in\mathcal A\) with \(Q_{\alpha\beta b}\cap I=\varnothing\). By \eqref{eq:metric-cell-mass},
\[
 \mu(\operatorname{int}Q_{\alpha\beta b})\gtrsim\mu(Q_{\alpha\beta b})\ge \delta \mu(Q_{\alpha\beta}).
\]
It follows that
\[
 \mu(B_k\setminus B_{k+1})
 \ge c\!\!\sum_{\substack{|\beta|=k\\Q_{\alpha\beta}\cap I\ne\varnothing}}
                \mu(Q_{\alpha\beta})
 \ge c\mu(B_k),
\]
for some constant $c>0$.
Thus \(\mu(I)\le\mu(B_k)\le(1-c)^k\mu(Q_\alpha)\to0\), so \(\mu(\partial Q_\alpha)=0\).

It remains to prove the second inequality in \eqref{eq:child-mass}.
\begingroup
By (2),
\[
 \mu(Q_\alpha)=\sum_{a\in\mathcal A}\mu(Q_{\alpha a}).
\]
\endgroup
Thus for \(a'\ne a\),
\[
 \mu(Q_{\alpha a})
 \le \mu(Q_\alpha)-\mu(Q_{\alpha a'})
 \le (1-\delta)\mu(Q_\alpha).
\]

\end{proof}

\subsection{Energy and measure on subsquares}
	Recall that $C_n=E_p(u_n)$ and that $C_n\asymp1$
	by \eqref{eq:critical-capacity}.
\begin{lemma}\label{lem 3.4}
We have the following inequality.
\begin{equation}\label{eq:energy-mass-sum}
    C_n\lesssim \sum_{Q^{(n)}\in\mathcal Q_n}\mathsf E_n(Q^{(n)})^{1/q}\mu(Q^{(n)})^{1/p}.
\end{equation}
\end{lemma}

\begin{proof}
Set \(K_i=K\cap\{x=i\}\) for \(i=0,1\), and \(\theta_0=\theta(K_0,K_1)\). Set \(f(v)=\min\{1,\theta_0^{-1}\theta(v,K_0)\},\> v\in V(G_n)\). Then it satisfies \(f|_{K_i\cap V(G_n)}=i\). For \(Q^{(n)}\in\mathcal Q_n\), \eqref{eq:metric-cell-mass} yields
\[
 \sum_{e\subset\partial Q^{(n)}}|\Delta_e f|^p
 \le4\theta_0^{-p}\diam_\theta(K\cap Q^{(n)})^p\lesssim \mu(Q^{(n)}).
\]
Since \(f-u_n=0\) on \(x=0,1\) and \(u_n\) is harmonic at the other vertices, \eqref{eq:current-pairing} implies
\[
 \sum_{e\in E_n^{1/2}}c_eJ_p(\Delta_e u_n)\Delta_e(f-u_n)
 =\sum_{v\in V(G_n)}(f-u_n)(v)\Lambda_{u_n}(v)=0 .
\]
Then by H\"older's inequality,
\begin{equation*}
 \begin{aligned}
 C_n
 &=\sum_{Q^{(n)}\in\mathcal Q_n}\sum_{e\subset\partial Q^{(n)}}J_p(\Delta_e u_n)\,\Delta_e f\\
 &\le\sum_{Q^{(n)}\in\mathcal Q_n}\mathsf E_n(Q^{(n)})^{1/q}
       \left(\sum_{e\subset\partial Q^{(n)}}|\Delta_e f|^p\right)^{1/p}\\
 &\lesssim \sum_{Q^{(n)}\in\mathcal Q_n}\mathsf E_n(Q^{(n)})^{1/q}\mu(Q^{(n)})^{1/p}.
 \end{aligned}
\end{equation*}
\end{proof}

Now we can select a cell with the desired energy-mass stable property.
\begin{lemma}\label{lem:finite-cell-selection}
Let \(m\ge1\) be an integer. Then for all sufficiently large \(n\), there is a word \(\alpha\) with \(|\alpha|\le n-m\) and \(\mathsf E_n(Q_\alpha)>0\) such that
\[
 \frac{\mu(Q_{\alpha\beta})}{2^{1/2}\mu(Q_\alpha)}
 \le \frac{\mathsf E_n(Q_{\alpha\beta})}{\mathsf E_n(Q_\alpha)}
 \le\frac{2^{1/2}\mu(Q_{\alpha\beta})}{\mu(Q_\alpha)}
 \qquad(|\beta|\le m).
\]
\end{lemma}

\begin{proof}
Take $n$ sufficiently large. For \(0\le k\le n\), put 
\[
a^{(n)}_k=\sum_{|\alpha|=k}\sqrt{\mu(Q_\alpha^{(k)})\mathsf E_n(Q_\alpha^{(k)})} .
\] 
Note that \(\sum_a \mathsf E_n(Q_{\alpha a})=\mathsf E_n(Q_\alpha)\) and \(\mu(Q_\alpha)=\sum_{a\in\mathcal{A}} \mu(Q_{\alpha a})\) by Lemma \ref{lem:cell-masses} (2). By this and the Cauchy--Schwarz inequality,
\[
 \sum_{a\in\mathcal A}\sqrt{\mu(Q_{\alpha a}) \mathsf E_n(Q_{\alpha a})}
 \le\sqrt{\mu(Q_\alpha)\mathsf E_n(Q_\alpha)}.
\]
Therefore,
\[
 \sqrt{\mu(K) C_n}=a^{(n)}_0\ge\cdots\ge a^{(n)}_n .
\]
Since \(C_n\asymp1\), Lemma \ref{lem 3.4}, \(2/q<1\) and Jensen's inequality with weights \(\mu(Q_\alpha^{(n)})/\mu(K)\) yield that there is a constant $c>0$ such that
\[
 c\le\sum_{|\alpha|=n}\mu(Q_\alpha^{(n)})
       \sqrt{\mathsf E_n(Q_\alpha^{(n)})/\mu(Q_\alpha^{(n)})}^{2/q}
 \le\mu(K)^{1-2/q}(a^{(n)}_n)^{2/q} .
\]
Here we use $1/p+1/q=1$ in the first inequality. This gives $c'>0$ independent of $n$ such that $a^{(n)}_n\ge c'$.

Fix \(0\le k\le n-m\) and \(\alpha\) with \(|\alpha|=k\) and \(\mathsf E_n(Q_\alpha)>0\). For \(|\beta|=m\), set
\[
 b^{(\alpha)}_\beta=\frac{\mu(Q_{\alpha\beta})}{\mu(Q_\alpha)},\qquad
 c^{(\alpha)}_\beta=\frac{\mathsf E_n(Q_{\alpha\beta})}{\mathsf E_n(Q_\alpha)}.
\]
Then we have
\[
 \sum_{|\beta|=m}b^{(\alpha)}_\beta=\sum_{|\beta|=m}c^{(\alpha)}_\beta=1.
\]
We also know $b^{(\alpha)}_\beta\ge\delta^m$ by Lemma \ref{lem:cell-masses} (3).
Note that if \(c^{(\alpha)}_\beta/b^{(\alpha)}_\beta\notin[2^{-1/2},2^{1/2}]\) for some \(\beta\), then
\[
 2\left(1-\sum_{|\beta|=m}\sqrt{b^{(\alpha)}_\beta c^{(\alpha)}_\beta}\right)
 =\sum_{|\beta|=m}(\sqrt{b^{(\alpha)}_\beta}-\sqrt{c^{(\alpha)}_\beta})^2
 \ge \delta^m(1-2^{-1/4})^2.
\]
If such a \(\beta\) exists for every \(\alpha\) with \(|\alpha|=k\) and \(\mathsf E_n(Q_\alpha^{(k)})>0\), then
\[
 a^{(n)}_{k+m}=\sum_{\substack{|\alpha|=k\\\mathsf E_n(Q_\alpha)>0}}\sum_{|\beta|=m} \sqrt{b^{(\alpha)}_\beta c^{(\alpha)}_\beta}\sqrt{\mu(Q_\alpha)\mathsf{E}_n(Q_\alpha)}
 \le\bigl(1-\tfrac12\delta^m(1-2^{-1/4})^2\bigr)a^{(n)}_k .
\]
If this holds at every \(k=0,m,\ldots,(\lfloor n/m\rfloor-1)m\),
\[
 c'\le a^{(n)}_n\le
 \bigl(1-\tfrac12\delta^m(1-2^{-1/4})^2\bigr)^{\lfloor n/m\rfloor}\sqrt{\mu(K)C_n}.
\]
Choosing $n$ sufficiently large gives a contradiction, since $C_n\asymp 1$.
Thus some \(\alpha\) satisfies \(2^{-1/2}b^{(\alpha)}_\beta\le c^{(\alpha)}_\beta\le 2^{1/2}b^{(\alpha)}_\beta\) for all \(|\beta|=m\). For \(|\beta|<m\), sum these bounds over the words \(\beta\gamma\) with \(|\gamma|=m-|\beta|\).
\end{proof}

\subsection{Oscillation bounds for both potentials}

	To prove \eqref{eq 3.2} and \eqref{eq:finite-cell-osc},
	we first estimate the oscillations of $u_n$
	and $u_n^*$ in terms of local energies.

For \(a,b\in \mathbb R^2\), define the metric \(d_\infty(a,b)=\max\{|x(a)-x(b)|,|y(a)-y(b)|\}\).
\begingroup
For \(Q^{(k)}\in\mathcal Q_k\), set
\[
 \mathcal N(Q^{(k)})=\{Q'^{(k)}\in\mathcal Q_k:Q'^{(k)}\cap Q^{(k)}\ne\varnothing\}.
\]
Note that \(\#\mathcal N(Q^{(k)})\le 9\).
\endgroup


\begin{lemma}\label{lem:dual-osc-square}
Let \(0\le k\le n\) and \(Q^{(k)}\in\mathcal Q_k\). If
\(d_\infty(Q^{(k)},\partial Q^{(0)})\ge 3^{-k}\), then
\[
 \osc_{V^*(Q^{(k)})}u_n^*
 \le C\left(\sum_{Q'^{(k)}\in\mathcal N(Q^{(k)})}\mathsf E_n(Q'^{(k)})\right)^{1/q}.
\]
Here \(C>0\) is independent of \(n,Q^{(k)}\).
\end{lemma}

\begin{proof}
Take \(V'=\{x\in V(G_n): d_\infty(x,Q^{(k)})<3^{-k}\}\) and let \(E(G'^*)\) be 
\[
 \{e^*:e\subset\partial Q^{(n)},\ Q^{(n)}\in\mathcal Q_n,\ Q^{(n)}\subset Q^{(k)}\}
\]
and let $V(G'^*)$ be the ends of those edges. Let $G'^*=(V(G'^*), E(G'^*))$. Clearly, \(G'^*\) is connected.
Note that \(\osc_{V^*(Q^{(k)})}u_n^*\le\osc_{V(G'^*)}u_n^*\) by \eqref{eq:dual-midpoint-reading}. For $e\in \widehat E(V')$, let $\ell_e=\theta(e^-,e^+)$. 

Now we check conditions (C1), (C2), and (C3) in Lemma \ref{lem:dual-contour-osc}. (C1) is obvious. We then first check (C2).
Let \(\pi\) be a path in $G_n$ from \(x\in V(G_n)\cap Q^{(k)}\) to a vertex \(z\notin V'\). For \(y\in K\cap Q^{(k)}\) with \(\theta(x,y)\ge\frac12\diam_\theta(K\cap Q^{(k)})\), we have \(d(x,y)\le\sqrt2\,3^{-k},\ d(x,z)\ge 3^{-k}\). Then by \eqref{eq:qs} and \eqref{eq:metric-cell-mass},
\[
 \sum_{e\in\pi}\theta(e^-,e^+)\ge\theta(x,z)
 \ge \frac{\diam_\theta(K\cap Q^{(k)})}{2\eta_{\rm QS}(\sqrt2)}
 \gtrsim\mu(Q^{(k)})^{1/p}.
\]
This checks (C2) for $L\asymp \mu(Q^{(k)})^{1/p}$.
As for (C3), by \eqref{eq:dual}, \(\Delta_{e^*} u_n^*\ne0\) yields \(\Delta_{e^*} u_n^*\,\Delta_e u_n>0\). 

Now by Lemma~\ref{lem:dual-contour-osc} and H\"older's inequality,
\begin{equation}
 \begin{aligned}
 \mu(Q^{(k)})^{1/p}\osc_{V(G'^*)}u_n^*
 &\lesssim\sum_{e\in\widehat E(V')}\theta(e^-,e^+)|\Delta_{e^*} u_n^*|\\
 &\le \left(\sum_{e\in\widehat E(V')}c_e\theta(e^-,e^+)^p\right)^{1/p}
       \left(\sum_{e\in\widehat E(V')}c_{e^*}|\Delta_{e^*} u_n^*|^q\right)^{1/q}.
 \end{aligned}\label{eq 3.7}
\end{equation}

\begingroup
Note that if \(e\in\widehat E(V')\) and \(e\subset\partial Q^{(n)}\) for some \(Q^{(n)}\in\mathcal Q_n\), then the level \(k\) square \(Q'^{(k)}\) containing \(Q^{(n)}\) meets \(V'\). Thus
\[
 d_\infty(Q'^{(k)},Q^{(k)})<3^{-k}.
\]
The left-hand side is an integer multiple of \(3^{-k}\), so it equals \(0\).
\endgroup
Then by \eqref{eq:metric-cell-mass}, Lemma~\ref{lem:cell-masses} and \eqref{eq:edge-energy},
\[
 \begin{aligned}
 \sum_{e\in\widehat E(V')}c_e\theta(e^-,e^+)^p
 &\le 4\sum_{Q'^{(k)}\in\mathcal N(Q^{(k)})}\sum_{Q^{(n)}\in\mathcal Q_n,\ Q^{(n)}\subset Q'^{(k)}} \diam_\theta(K\cap Q^{(n)})^p \\
 &\lesssim\sum_{Q'^{(k)}\in\mathcal N(Q^{(k)})}\mu(Q'^{(k)})\lesssim\mu(Q^{(k)}),
 \end{aligned}
\]
and 
\[
 \sum_{e\in\widehat E(V')}c_{e^*}|\Delta_{e^*} u_n^*|^q
 =\sum_{e\in\widehat E(V')}c_e|\Delta_e u_n|^p
 \le\sum_{Q'^{(k)}\in\mathcal N(Q^{(k)})}\mathsf E_n(Q'^{(k)}).
\]
Substituting these into \eqref{eq 3.7} gives the desired estimate.
\end{proof}

\begin{lemma}\label{lem:primal-osc-square}
Let \(0\le k\le n\) and \(Q^{(k)}\in\mathcal Q_k\). If
\(d_\infty(Q^{(k)},\partial Q^{(0)})\ge 3^{-k}\), then
\[
 \osc_{V(Q^{(k)})}u_n
 \le C\left(\sum_{Q'^{(k)}\in\mathcal N(Q^{(k)})}\mathsf E_n(Q'^{(k)})\right)^{1/p}.
\]
Here \(C>0\) is independent of \(n,Q^{(k)}\).
\end{lemma}

\begin{proof}
Let \(E'\) be the set of sides of level $n$ retained squares of \(\bigcup\mathcal N(Q^{(k)})\). For \(e\in E'\), cut \(e^*\) at \(m_e\) if one endpoint lies outside \(\bigcup\mathcal N(Q^{(k)})\) or is \(v_J^*\) with \(\ell(J)\ge3^{-k}\). Let \(G'^*\) be the graph that consists of the resulting edges and their endpoints.
	See Figure~\ref{fig:local-dual-graph} for an illustration of
	\(G'^*\).
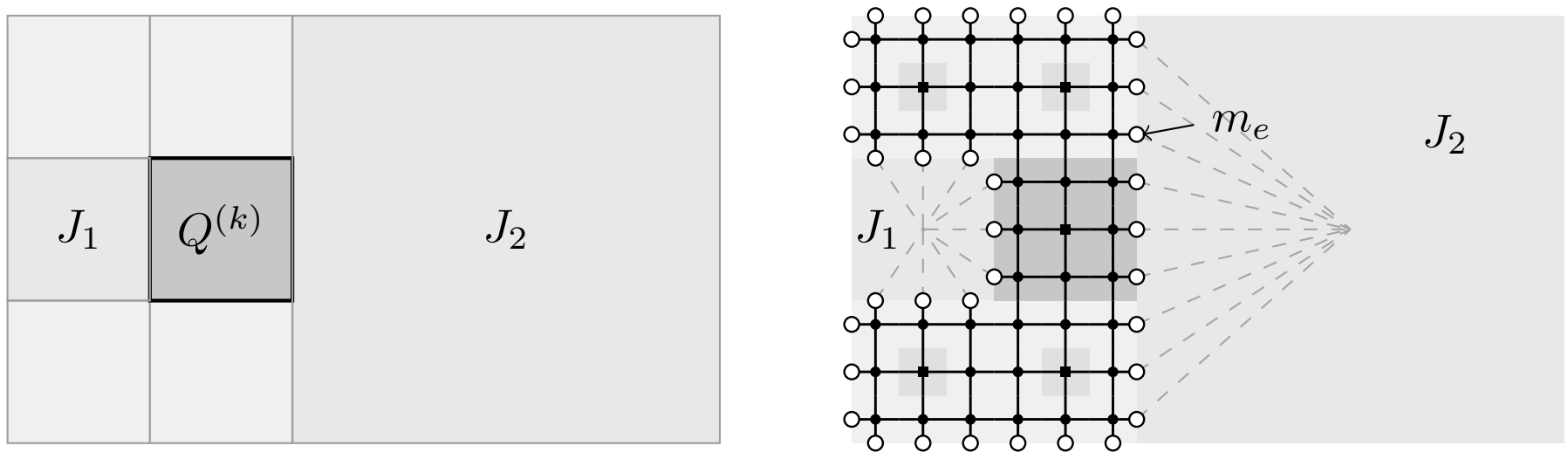
\begin{figure}[htbp]
	\centering
	\begin{tikzpicture}[x=.36cm,y=.36cm,
		every node/.style={font=\small},
		coarse/.style={draw=gray!75,thin},
		dual/.style={black,line width=.55pt},
		cut/.style={draw=black,fill=white,line width=.45pt}]
		
		\begin{scope}
			\fill[gray!18] (0,3) rectangle (3,6);
			\fill[gray!18] (6,0) rectangle (15,9);
			
			\foreach \a/\b in {0/0,1/0,1/1,0/2,1/2}{
				\begin{scope}[shift={(3*\a,3*\b)}]
					\fill[black!6] (0,0) rectangle (3,3);
					\draw[coarse] (0,0) rectangle (3,3);
				\end{scope}
			}
			
			\fill[black!22] (3,3) rectangle (6,6);
			\draw[thick,black] (3,3) rectangle (6,6);
			
			\draw[coarse] (0,3) rectangle (3,6);
			\draw[coarse] (6,0) rectangle (15,9);
			
			\node at (4.5,4.5) {$Q^{(k)}$};
			\node at (1.5,4.5) {$J_1$};
			\node at (10.5,4.5) {$J_2$};
			
			\node[below] at (7.5,-0.45)
			{(a) $\mathcal N(Q^{(k)})$};
		\end{scope}

		\begin{scope}[xshift=6.4cm]
			
			\fill[gray!18] (0,3) rectangle (3,6);
			\fill[gray!18] (6,0) rectangle (15,9);
			
			\foreach \a/\b in {0/0,1/0,1/1,0/2,1/2}{
				\begin{scope}[shift={(3*\a,3*\b)}]
					\fill[black!6] (0,0) rectangle (3,3);
					\fill[gray!24] (1,1) rectangle (2,2);
				\end{scope}
			}
			
			\fill[black!22] (3,3) rectangle (6,6);

			\foreach \a/\b in {0/0,1/0,1/1,0/2,1/2}{
				\begin{scope}[shift={(3*\a,3*\b)}]
					
					\foreach \i/\j in {
						0/0,1/0,2/0,
						0/1,2/1,
						0/2,1/2,2/2
					}{
						\draw[dual]
						(\i+.5,\j)--(\i+.5,\j+1)
						(\i,\j+.5)--(\i+1,\j+.5);
						
						\fill (\i+.5,\j+.5) circle (1.15pt);
					}
					
					\draw[dual]
					(1.5,1)--(1.5,2)
					(1,1.5)--(2,1.5);
					
					\fill (1.5,1.5)
					++(-.11,-.11) rectangle ++(.22,.22);
					
				\end{scope}
			}

			\foreach \t in {.5,1.5,2.5}{
				\draw[gray!70,dashed,thin]
				(\t,3)--(1.5,4.5);
				
				\draw[gray!70,dashed,thin]
				(\t,6)--(1.5,4.5);
			}
			
			\foreach \t in {3.5,4.5,5.5}{
				\draw[gray!70,dashed,thin]
				(3,\t)--(1.5,4.5);
			}

			\foreach \t in {
				.5,1.5,2.5,3.5,4.5,5.5,6.5,7.5,8.5
			}{
				\draw[gray!70,dashed,thin]
				(6,\t)--(10.5,4.5);
			}

			\foreach \t in {.5,1.5,2.5,3.5,4.5,5.5}{
				\draw[cut] (\t,0) circle (1.6pt);
				\draw[cut] (\t,9) circle (1.6pt);
			}
			
			\foreach \t in {
				.5,1.5,2.5,3.5,4.5,5.5,6.5,7.5,8.5
			}{
				\draw[cut] (6,\t) circle (1.6pt);
			}
			
			\foreach \t in {.5,1.5,2.5,6.5,7.5,8.5}{
				\draw[cut] (0,\t) circle (1.6pt);
			}

			\foreach \t in {.5,1.5,2.5}{
				\draw[cut] (\t,3) circle (1.6pt);
				\draw[cut] (\t,6) circle (1.6pt);
			}
			
			\foreach \t in {3.5,4.5,5.5}{
				\draw[cut] (3,\t) circle (1.6pt);
			}

			\node at (.55,4.5) {$J_1$};
			\node at (12.5,6.5) {$J_2$};
			
			\node[right] (midlabel) at (7.2,6.7) {$m_e$};
			\draw[->,thin] (midlabel.west)--(6.12,6.5);
			
			\node[below] at (7.5,-0.45) {(b) $G'^*$};
			
		\end{scope}
		
	\end{tikzpicture}
	
	\caption{The neighbourhood of $Q^{(k)}$ and the graph
		$G'^*$. In (b), the black solid segments are the
		retained parts of the dual edges. The open circles
		are the midpoints at which the edges are cut, and
		the dashed lines show the removed parts.}
	\label{fig:local-dual-graph}
\end{figure}

Now we define two cutoff functions $\chi_1^*,\chi_2^*$ on $G'^*$. We first define $V_0$ as in Definition~\ref{def 2.5} on \(G'^*\).

To define \(\chi_1^*\), take
\[
 V_0=Q^{(k)}\cap3^{-k}\mathbb Z^2.
\]
Give points in $V_0$ label $1$ and the other points of $3^{-k}\mathbb Z^2$ label $0$. We construct $\chi_1^*$ from these labels as in the proof of Lemma~\ref{lem:square-cutoffs}.

Note that there are at most two holes \(J\) with \(\ell(J)\ge3^{-k}\) and \(\partial J\cap Q^{(k)}\ne\varnothing\). If there are two such holes \(J_1,J_2\), take \(V_0=\partial J_1\cap3^{-k}\mathbb Z^2\) with label $1$ and give the other grid points label $0$ to define \(\chi_2^*\). If there are fewer than two such holes, set \(\chi_2^*=0\).



Now fix \(t\) strictly between the minimum and maximum of \(u_n\) on \(V(Q^{(k)})\), with \(t\notin u_n(V(G_n))\). Then there is a side \(e_0\) of \(Q^{(n)}\subset Q^{(k)}\) with
\[
 (u_n(e_0^-)-t)(u_n(e_0^+)-t)<0.
\]
Take a part of the path in Lemma~\ref{lem:threshold-path}. Starting from \(v_{Q^{(n)}}^*\), stop in each direction at the last vertex in $G'^*$. Note that either the two ends of the path have $\chi_2^*$-values $0,1$, or $v^*_{Q^{(n)}}$ and one of the ends have $\chi_1^*$-values $1,0$.   
Therefore we have
\[
 1\le\sum_{e\in E'}\bigl(|\Delta_{e^*}\chi_1^*|+|\Delta_{e^*}\chi_2^*|\bigr)
       \mathbf1_{\{(u_n(e^-)-t)(u_n(e^+)-t)<0\}}.
\]
Integrating in \(t\) and using H\"older's inequality and the energy bounds for the cutoff functions, we obtain, for some $C>0$, 
\[
\begin{aligned}
 \osc_{V(Q^{(k)})}u_n
 &\le\sum_{i=1}^2\sum_{e\in E'}|\Delta_{e^*}\chi_i^*|\,|\Delta_e u_n|\\
 &\le\sum_{i=1}^2
 \left(\sum_{e\in E'}c_{e^*}|\Delta_{e^*}\chi_i^*|^q\right)^{1/q}
 \left(\sum_{e\in E'}c_e|\Delta_e u_n|^p\right)^{1/p}\\
 &\le C\left(\sum_{Q'^{(k)}\in\mathcal N(Q^{(k)})}
      \mathsf E_n(Q'^{(k)})\right)^{1/p}.
\end{aligned}
\]
\end{proof}

\begin{proof}[Proof of Proposition~\ref{prop:finite-cell-estimates}]

Apply Lemma~\ref{lem:finite-cell-selection} with \(m=M+2\) to choose a word \(\alpha_0\). Set \(\alpha=\alpha_0(0,0)(2,2)\) and \(j=|\alpha|\). Then \(j\le n-M\), and for each \(|\beta|\le M\),
\[
 2^{-1/2}\lambda_{\alpha_0}\le \lambda_{\alpha\beta}\le 2^{1/2}\lambda_{\alpha_0} .
\]
The same bounds hold for \(\lambda_\alpha>0\), so \(\lambda_{\alpha\beta}/\lambda_\alpha\in[1/2,2]\). This proves \eqref{eq:finite-cell-energy}.

Fix \(|\beta|\le M\). By the choice of \(\alpha\),
\[
 d_\infty(Q_\alpha,\partial Q_{\alpha_0})=2\cdot3^{-j}.
\]
Every \(Q'\in\mathcal N(Q_{\alpha\beta})\) has side length \(3^{-(j+|\beta|)}\le 3^{-j}\) and meets \(Q_{\alpha\beta}\subset Q_\alpha\). Thus \(Q'\subset Q_{\alpha_0}\), and Lemma~\ref{lem:finite-cell-selection} gives
\[
 \mathsf E_n(Q')\le 2^{1/2}\lambda_{\alpha_0}\mu(Q')\le2\lambda_\alpha\mu(Q').
\]
Lemma~\ref{lem:cell-masses} gives
\[
\begin{aligned}
 \sum_{Q'\in\mathcal N(Q_{\alpha\beta})}\mathsf E_n(Q')
 &\le 2\lambda_\alpha\sum_{Q'\in\mathcal N(Q_{\alpha\beta})}\mu(Q')\\
 &\le C\lambda_\alpha\mu(Q_{\alpha\beta}).
\end{aligned}
\]
Since \(d_\infty(Q_{\alpha\beta},\partial Q^{(0)})\ge 2\cdot3^{-j}>\ell(Q_{\alpha\beta})\), apply Lemmas~\ref{lem:dual-osc-square} and~\ref{lem:primal-osc-square} to get \eqref{eq 3.2} and \eqref{eq:finite-cell-osc}.

\end{proof}

\section{Oscillation along paths and the dual potential near a hole}
\label{sec:hole}
	Throughout this section, fix \(n,M,\alpha\) as in
	Proposition~\ref{prop:finite-cell-estimates}
	and write \(j=|\alpha|\).
	Recall that
	\(\lambda_\alpha=\mathsf E_n(Q_\alpha)/\mu(Q_\alpha)\),
	and let \(\delta\) be the constant in
	\eqref{eq:child-mass}.
	
	Using the estimates of the proposition, we first
	obtain a lower bound for the oscillation of $u_n$
	along paths. We then find two adjacent squares
	above $J_\alpha$ for use in Section~\ref{sec:wall}.

\subsection{Oscillation of the unit potential along paths}

	By \eqref{eq:dual}, the energy on an edge is the
	product of the absolute differences of the two
	potentials. This is related to the classical
	construction of square tilings from electrical
	networks; see \cite{BSST}.
\begin{lemma}[Energy from voltage ranges]\label{lem:two-ranges}
Let \(I,I^*\subset\R\) be closed bounded intervals. Let \(\mathcal B\) be a set of pairs \((Q^{(n)},e)\) with \(Q^{(n)}\in\mathcal Q_n\) and \(e\subset\partial Q^{(n)}\). If
\[
 u_n(e^-),u_n(e^+)\in I,\qquad
 u_n^*(v_{Q^{(n)}}^*),u_n^*(m_e)\in I^*
 \qquad((Q^{(n)},e)\in\mathcal B),
\]
then
\[
 \sum_{(Q^{(n)},e)\in\mathcal B}|\Delta_e u_n|^p\le |I|\,|I^*|.
\]
\end{lemma}

\begin{proof}
For an interval \(I_0=[a,b]\), write \(\chi_{I_0}(s)=\min\{b,\max\{a,s\}\}\). Let \(f=\chi_I \circ u_n\) and \(g^*=\chi_{I^*}\circ u_n^*\). By \eqref{eq:dual}, we have \(\Delta_e f\,\Delta_{e^*}g^*\ge0\). Note that
\[
 \sum_{\substack{Q^{(n)}\in\mathcal Q_n\\e\subset\partial Q^{(n)}}}
 \bigl|g^*(v_{Q^{(n)}}^*)-\chi_{I^*}(u_n^*(m_e))\bigr|
 =|\Delta_{e^*}g^*| \qquad(e\in E_n^{1/2}).
\]
Now \eqref{eq:affine-edge}, \eqref{eq:pair-bound} and the values of \(u_n,u_n^*\) on \(\partial Q^{(0)}\) give
\[
\begin{aligned}
 \sum_{(Q^{(n)},e)\in\mathcal B}|\Delta_e u_n|^p
 &=\sum_{(Q^{(n)},e)\in\mathcal B}|\Delta_e f|\,
     \bigl|g^*(v_{Q^{(n)}}^*)-\chi_{I^*}(u_n^*(m_e))\bigr|\\
 &\le\sum_{e\in E_n^{1/2}}\Delta_e f\,\Delta_{e^*}g^*
 =-\sum_{e\subset\partial Q^{(0)}}g^*(m_e)\Delta_e f\\
 &=\bigl(\chi_I(1)-\chi_I(0)\bigr)
   \bigl(\chi_{I^*}(C_n)-\chi_{I^*}(0)\bigr)
 \le|I|\,|I^*|.
\end{aligned}
\]
\end{proof}

For the next two lemmas, fix \(m\ge j\) and \(Q_\beta^{(m)}\subset Q_\alpha^{(j)}\). Let \(\mathcal Q'\) consist of \(Q_\beta^{(m)}\) alone or of \(Q_\beta^{(m)}\) and a square \(Q_{\beta'}^{(m)}\subset Q_\alpha^{(j)}\) sharing a side with it. Let \(\pi\) be a path in \(G_n\) from \(v_-\) to \(v_+\). Assume that every edge of \(\pi\) is a side of a square \(Q^{(n)}\) contained in a member of \(\mathcal Q'\).

\begin{lemma}\label{lem:path-squares}
There is \(\varepsilon_0>0\) such that for each \(0<\varepsilon<\varepsilon_0\) there is an integer \(k(\varepsilon)\) for which the following holds. If \(0<\lambda\le1\), \(d(v_-,v_+)\ge\lambda 3^{-m}\) and \(m+k(\varepsilon)\le j+M\), then there are squares \(Q_{\beta_1},\ldots,Q_{\beta_N}\) with disjoint interiors, each contained in a member of \(\mathcal Q'\), such that
\[
 N\ge c_\lambda/\varepsilon,\quad
 V(Q_{\beta_i})\cap\pi\ne\varnothing,\quad
 \ell(Q_{\beta_i})\ge3^{-(j+M)}.
\]
Moreover,
\[
 \delta\varepsilon^p\mu(Q_\beta)<\mu(Q_{\beta_i})
 \le\varepsilon^p\mu(Q_\beta)\qquad(1\le i\le N).
\]
The constants \(\varepsilon_0,k(\varepsilon)\) are independent of \(\lambda,Q_\beta,M,n,j\), and \(c_\lambda>0\) is a constant independent of \(\varepsilon,Q_\beta,M,n,j\).
\end{lemma}

\begin{proof}
By Lemma~\ref{lem:cell-masses} (1), for some \(C\ge1\) we have
\[
 C^{-1}\mu(Q_\beta)\le\mu(Q^{(m)})\le C\mu(Q_\beta)
 \qquad(Q^{(m)}\in\mathcal Q').
\]
Fix \(0<\varepsilon<\varepsilon_0 :=C^{-1/p}\) and take \(k(\varepsilon)\) large enough so that \(C(1-\delta)^{k(\varepsilon)}\le\varepsilon^p\).  For each $Q^{(m)}_\gamma\in \mathcal{Q}'$ and every $\eta=\eta_1\eta_2\cdots\in \mathcal{A}^\infty$, choose  \(Q_{\gamma \eta_1\cdots\eta_k}\) such that
\[
 \mu(Q_{\gamma \eta_1\cdots\eta_k})\le\varepsilon^p\mu(Q_\beta)<\mu(Q_{\gamma\eta_1\cdots\eta_{k-1}}).
\]
By \eqref{eq:child-mass}, every selected square has level at most \(m+k(\varepsilon)\le j+M\) and
\[
 \mu(Q_{\gamma \eta_1\cdots\eta_{k}})\ge\delta\mu(Q_{\gamma\eta_1\cdots\eta_{k-1}})>\delta\varepsilon^p\mu(Q_\beta).
\]
It is clear that the distinct selected squares have disjoint interiors. 
It is easy to choose \(Q_{\beta_1},\ldots,Q_{\beta_N}\) from these squares such that 
\[
 v_-\in Q_{\beta_1},\qquad v_+\in Q_{\beta_N},\qquad
 \pi\cap K\cap Q_{\beta_i}\cap Q_{\beta_{i+1}}\ne\varnothing
 \qquad(1\le i<N).
\]
In particular \(V(Q_{\beta_i})\cap\pi\ne\varnothing\) for all \(i\). Choose \(v_i\in\pi\cap K\cap Q_{\beta_i}\cap Q_{\beta_{i+1}}\), and put \(v_0=v_-\), \(v_N=v_+\). Then
\[
 \theta(v_-,v_+)\le\sum_{i=1}^N\theta(v_{i-1},v_i)
 \le\sum_{i=1}^N\diam_\theta(K\cap Q_{\beta_i}).
\]
Since \(d(v_-,x)\le\sqrt5\,3^{-m}\) for \(x\in K\cap Q_\beta\), \eqref{eq:qs} and \eqref{eq:metric-cell-mass} give
\[
\begin{aligned}
 \mu(Q_\beta)^{1/p}
 &\lesssim\diam_\theta(K\cap Q_\beta)
 \le 2\eta_{\rm QS}(\sqrt5/\lambda)\theta(v_-,v_+)\\
 &\lesssim_\lambda\sum_{i=1}^N\diam_\theta(K\cap Q_{\beta_i})
 \lesssim_\lambda N\varepsilon\mu(Q_\beta)^{1/p}.
\end{aligned}
\]
This gives the lower bound for \(N\).
\end{proof}

\begin{lemma}\label{lem:path-osc}
For every \(0<\lambda\le1\) there are \(c_\lambda>0\) and an integer \(k_\lambda\), independent of \(Q_\beta,M,n,j\), such that
\begin{equation}\label{eq:path-osc}
 d(v_-,v_+)\ge\lambda 3^{-m},\quad m+k_\lambda\le j+M
 \Longrightarrow
 \osc_\pi u_n\ge c_\lambda(\lambda_\alpha\mu(Q_\beta))^{1/p}.
\end{equation}
In particular, for every side \(I\) of \(Q_\beta^{(m)}\),
\begin{equation}\label{eq:cell-side}
 m+k_1\le j+M
 \quad\Longrightarrow\quad
 \osc_{I\cap V(Q_\beta)}u_n\ge c_1(\lambda_\alpha\mu(Q_\beta))^{1/p}.
\end{equation}
\end{lemma}

\begin{proof}
Fix \(0<\lambda\le1\) and suppose \(d(v_-,v_+)\ge\lambda 3^{-m}\). Let \(0<\varepsilon<\varepsilon_0\) be chosen. Suppose \(m+k(\varepsilon)\le j+M\). Take \(Q_{\beta_1},\ldots,Q_{\beta_N}\) from Lemma~\ref{lem:path-squares}. By \eqref{eq:finite-cell-energy},
\begin{equation}
\begin{aligned}
 \sum_{i=1}^N\mathsf E_n(Q_{\beta_i})
 &\ge \tfrac12\lambda_\alpha\sum_{i=1}^N\mu(Q_{\beta_i})
 \ge \tfrac12 N\delta\varepsilon^p\lambda_\alpha\mu(Q_\beta)\\
 &\ge \frac{1}{2} \delta c_\lambda\varepsilon^{p-1}\lambda_\alpha\mu(Q_\beta).\label{eq 4.3}
\end{aligned}
\end{equation}

By \eqref{eq 3.2},
\[
 \osc_{V(Q_{\beta_i})}u_n
 \le C(\lambda_\alpha\mu(Q_{\beta_i}))^{1/p}
 \le C\varepsilon(\lambda_\alpha\mu(Q_\beta))^{1/p}.
\]
Since \(V(Q_{\beta_i})\cap\pi\ne\varnothing\) and the estimate above, all values of $u_n$ on $Q_{\beta_i}, 1\le i\le N$ lie in the interval
\[
 I=\bigl[\min_\pi u_n-C\varepsilon(\lambda_\alpha\mu(Q_\beta))^{1/p},\
          \max_\pi u_n+C\varepsilon(\lambda_\alpha\mu(Q_\beta))^{1/p}\bigr].
\]
Let \(I^*\) be the shortest closed interval containing
\(\bigcup_{Q^{(m)}\in\mathcal Q'}u_n^*(V^*(Q^{(m)}))\).
By \eqref{eq:finite-cell-osc} and Lemma~\ref{lem:cell-masses} (1), for some constant $C'>0$,
\[
 |I^*|\le\sum_{Q^{(m)}\in\mathcal Q'}\osc_{V^*(Q^{(m)})}u_n^*
 \le C'(\lambda_\alpha\mu(Q_\beta))^{1/q}.
\]
Applying Lemma~\ref{lem:two-ranges} to the sides of the level \(n\) squares contained in the \(Q_{\beta_i}\) gives, for some constant $C_0>0$,
\[
\begin{aligned}
 \sum_{i=1}^N\mathsf E_n(Q_{\beta_i})
 &\le |I|\,|I^*|\\
 &\le C_0(\lambda_\alpha\mu(Q_\beta))^{1/q}\osc_\pi u_n
      +C_0\varepsilon\lambda_\alpha\mu(Q_\beta).
\end{aligned}
\]
Combining this with \eqref{eq 4.3}, we obtain
\[
 C_0(\lambda_\alpha\mu(Q_\beta))^{1/q}\osc_\pi u_n
 \ge (\frac{1}{2}\delta c_\lambda\varepsilon^{p-1}-C_0\varepsilon)
       \lambda_\alpha\mu(Q_\beta).
\]
Since \(p<2\), we can choose \(\varepsilon\) small so that \(C_0\le \frac{1}{4}\delta c_\lambda\varepsilon^{p-2}\). Then the right-hand side is at least
\(\tfrac14 \delta c_\lambda\varepsilon^{p-1}\lambda_\alpha\mu(Q_\beta)\).
Set \(k_\lambda=k(\varepsilon)\). \eqref{eq:path-osc} then follows. 
\end{proof}

\subsection{Two adjacent squares above a hole}

Note that \(I_3(J_\alpha)=I_1(Q_{\alpha(1,2)})\). For \(L>0\) and $z\in \mathbb R^2$, set
\[
 Q_L(z)=z+[0,L]^2.
\]
For $z_1\in \mathbb R$, define $\rho_{z_1}:\mathbb R^2\to \mathbb R^2$ by
\[
\rho_{z_1}(v)=(2z_1-x(v),y(v)), v\in \mathbb R^2.
\]

\begin{lemma}\label{lem:positive-bank-pair}
There is an integer \(k\ge2\) such that the following holds once \(M\ge k\). For $r_0=3^{-j-k}$, there are \(z=(z_1,z_2)\in I_3(J_\alpha)\cap r_0\mathbb Z^2\) and \(\sigma\in\{-1,1\}\) such that \(\rho_{z_1} Q_{r_0}(z),Q_{r_0}(z)\in\mathcal Q_{j+k}\) and
\[
 \sigma\bigl(u_n^*(v_S^*)-u_n^*(v_{J_\alpha}^*)\bigr)>0
 \quad\bigl(S\in\mathcal Q_n\cup\mathcal J_n,\ S\subset\rho_{z_1}Q_{r_0}(z)\cup Q_{r_0}(z)\bigr).
\]
\end{lemma}

\begin{proof}
Take \(C\) from \eqref{eq 3.2} and \(k_1,c_1\) from \eqref{eq:cell-side}. Choose \(k\ge\max\{2,1+k_1\}\) so that \(6C(1-\delta)^{k/p}<c_1\delta^{1/p}\), and suppose \(M\ge k\). Let \(t_-,t_+\) be the minimum and maximum of \(u_n\) on \(I_3(J_\alpha)\cap V(Q_{\alpha(1,2)})\). By \eqref{eq:cell-side} and \eqref{eq:child-mass},
\[
 t_+-t_-\ge c_1(\lambda_\alpha\mu(Q_{\alpha(1,2)}))^{1/p}
 \ge c_1(\delta\lambda_\alpha\mu(Q_\alpha))^{1/p}.
\]
Choose \(t\notin u_n(V(G_n))\) with
\[
 t_-+\tfrac13(t_+-t_-)<t<t_+-\tfrac13(t_+-t_-).
\]
There must be an edge \(e\subset I_3(J_\alpha)\) for which
\((u_n(e^-)-t)(u_n(e^+)-t)<0\). The points of $I_3(J_\alpha)\cap r_0 \mathbb Z^2$ divide \(I_3(J_\alpha)\) into \(3^{k-1}\) intervals of length \(r_0\). The interval containing \(e\) surely has an endpoint \(z\) in the relative interior of \(I_3(J_\alpha)\). The two squares above the intervals meeting at \(z=(z_1,z_2)\) are retained, written as
\[
 \rho_{z_1} Q_{r_0}(z)=z+([-r_0,0]\times[0,r_0]),\quad Q_{r_0}(z)=z+[0,r_0]^2.
\]
See the following figure for a demonstration.
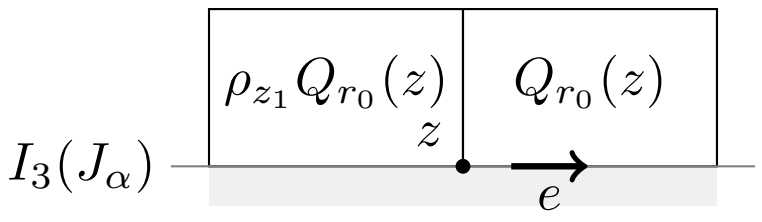
\begin{center}
\begin{tikzpicture}[x=1.68cm,y=1.04cm,every node/.style={font=\small}]
 \fill[gray!12] (-1,-.25) rectangle (1,0);
 \draw (-1,0) rectangle (0,1) (0,0) rectangle (1,1);
 \draw[gray] (-1.15,0)--(1.15,0);
 \draw[very thick,black,->] (.19,0)--(.49,0);
 \fill (0,0) circle (1.4pt);
 \node[above left] at (0,0) {\(z\)};
 \node[below] at (.34,0) {\(e\)};
 \node at (-.5,.54) {\(\rho_{{z_1}}Q_{r_0}{(z)}\)};
 \node at (.5,.54) {\(Q_{r_0}{(z)}\)};
 \node[left] at (-1.13,0) {\(I_3(J_\alpha)\)};
\end{tikzpicture}
\end{center}
An important observation is that by \eqref{eq:child-mass} and \eqref{eq 3.2},
\[
 \max_{Q\in\{\rho_{z_1}Q_{r_0}(z),Q_{r_0}(z)\}}\osc_{V(Q)}u_n
 \le C(1-\delta)^{k/p}(\lambda_\alpha\mu(Q_\alpha))^{1/p}
 <(t_+-t_-)/6.
\]
Since \(t\) lies between \(u_n(e^-)\) and \(u_n(e^+)\), we have \(|u_n(z)-t|<(t_+-t_-)/6\). Thus, for \(v\in V(\rho_{z_1}Q_{r_0}(z))\cup V(Q_{r_0}(z))\),
\[
 |u_n(v)-t|\le |u_n(v)-u_n(z)|+|u_n(z)-t|
 <(t_+-t_-)/3.
\]
Therefore we have $t_-<u_n(v)<t_+$.

Orient \(e\) from left to right. Its dual edge runs from \(v_{J_\alpha}^*\) to \(v_{Q^{(n)}}^*\), where \(Q^{(n)}\subset\rho_{z_1}Q_{r_0}(z)\cup Q_{r_0}(z)\) and \(e\subset\partial Q^{(n)}\). Since \(c_e=1\), \eqref{eq:dual} gives
\[
 u_n^*(v_{Q^{(n)}}^*)-u_n^*(v_{J_\alpha}^*)=J_p(\Delta_e u_n)\ne0.
\]
Let \(\sigma\)  be the sign of this difference.

Let \(e'^*\) join two square centers in the dual network in $\rho_{z_1} Q_{r_0}(z)\cup Q_{r_0}(z)$. Both endpoints of \(e'\) lie in \(V(\rho_{z_1}Q_{r_0}(z))\cup V(Q_{r_0}(z))\). If \(\Delta_{e'}u_n=0\), then $u_n^*({e'}_*^{-})=u_n^*({e'}_*^{+})$ by \eqref{eq:dual}. Otherwise choose \(t'\notin u_n(V(G_n))\) between \(u_n((e')^-)\) and \(u_n((e')^+)\). Since \(t'\in(t_-,t_+)\), an edge $e_0$ in $E(G_n)$ on \(I_3(J_\alpha)\) crosses \(t'\). By Lemma~\ref{lem:threshold-path}, $e_0^*$ and $e'^{*}$ are on one simple path along which \(u_n^*\) strictly increases. The path visits \(v_{J_\alpha}^*\) before both endpoints of \(e'^*\) or after both. Hence
\[
 \bigl(u_n^*({e'}_*^-)-u_n^*(v_{J_\alpha}^*)\bigr)
 \bigl(u_n^*({e'}_*^+)-u_n^*(v_{J_\alpha}^*)\bigr)>0 .
\]
This finishes the proof.
\end{proof}


\section{The dual potential and its reflection}
\label{sec:wall}

	We finish the proof of Theorem~\ref{thm:main}
	by comparing the dual potential with its
	reflection across the common side of the two
	squares given by Lemma~\ref{lem:positive-bank-pair}.

\subsection{Local networks and reflected potentials}

Fix \(n,M,Q_\alpha\) as in Proposition~\ref{prop:finite-cell-estimates}, and \(z,r_0,\sigma\) as in Lemma~\ref{lem:positive-bank-pair}. We work on the two squares \(Q_{r_0}(z)\) and \(\rho_{z_1}Q_{r_0}(z)\).

\begin{definition}[Local networks]\label{def:local-wall-networks}
(1) Set \(G=G_{\rho_{z_1}Q_{r_0}(z)}\cup G_{Q_{r_0}(z)}\). For \(e\in E(G)\), let \(c_e\) be its weight, equal to the number of \(Q^{(n)}\in\mathcal Q_n\) with \(e\subset \partial Q^{(n)}\subset Q_{r_0}(z)\cup \rho_{z_1}Q_{r_0}(z)\). Here we use $c_e$ with a little abuse of notation. The count is taken only over the two chosen squares, so
	\(c_e\) may differ from its value in \(G_n\).

(2) To define \(G^*\), connect \(G_{\rho_{z_1}Q_{r_0}(z)}^*\) and \(G_{Q_{r_0}(z)}^*\) in the following way. If two level \(n\) squares on opposite sides of \(x=z_1\) share a side \(e\), replace the two edges connecting their centers to \(m_e\) by one edge joining their centers. 
The dual relation is defined as in Definition \ref{def:dual}. Use the weight relation \(c_{e^*}=c_e^{1-q}\) as before. Here we use $e^*,c_{e^*}$ with a little abuse of notation.
\end{definition}
Throughout this section, \(c_e\) and
	\(c_{e^*}\) denote the weights in the local networks
	\(G\) and \(G^*\), respectively.

We focus on $(G, E_p)$ and $(G^*,E^{*}_q)$ in this section. Here we use $E_p,E_q^*$ with a little abuse of notation.

Use \eqref{eq:dual-midpoint-reading} to define \(u_n^*\) at midpoints \(m_e\) in \(V(G^*)\).

\begin{proposition}\label{prop:wall-restriction}
For \(e\in E(G)\), the current of \(u_n^*\) on \(e^*\) in \(G^*\) equals its current on the corresponding dual edge of \(G_n^*\). Thus
\[
 c_{e^*}J_q(\Delta_{e^*}u_n^*)=\Delta_e u_n
 \qquad(e\in E(G)).
\]
Moreover, \(u_n^*\) is \(q\)-harmonic at every square or hole center in \(V(G^*)\).
\end{proposition}

\begin{proof}
This can be checked directly.
\end{proof}

	For \(v^*\in V(G^*)\), set
	\[
	u_{0,n}^*(v^*)=\sigma\bigl(u_n^*(v^*)-u_n^*(v_{J_\alpha}^*)\bigr),\qquad
	u_{1,n}^*(v^*)=u_{0,n}^*(\rho_{z_1}(v^*)).
	\]

\begin{proposition}\label{prop:local-wall-potentials}
(1) On \(G^*\) we have
\begin{equation}\label{eq:local-wall-current}
 \begin{aligned}
 c_{e^*}J_q(\Delta_{e^*}u_{0,n}^*)&=\sigma\Delta_e u_n,\\
 c_{e^*}J_q(\Delta_{e^*}u_{1,n}^*)&=-\sigma\Delta_e(u_n\circ\rho_{z_1})
 \end{aligned}
 \qquad(e\in E(G)).
\end{equation}

(2) At every square or hole center \(v^*\in V(G^*)\),
\[
 \Lambda_{u_{0,n}^*}^*(v^*)=\Lambda_{u_{1,n}^*}^*(v^*)=0;\quad
 u_{0,n}^*(v^*),\ u_{1,n}^*(v^*)>0.
\]

(3) At \(m_e\in V(G^*)\) with \(e\subset\{y=z_2\}\), $u_{i,n}^*(m_e)=0,\ i=0,1$.

(4) For \(Q^{(k)}\in\mathcal Q_k\), \(k\le n\) with $Q^{(k)}\subset Q_{r_0}(z)\cup \rho_{z_1}Q_{r_0}(z)$,
\begin{equation}\label{eq:local-owned-energy}
 E_q^{*,Q^{(k)}}(u_{0,n}^*)=\mathsf E_n(Q^{(k)}),\qquad
 E_q^{*,Q^{(k)}}(u_{1,n}^*)=\mathsf E_n(\rho_{z_1}Q^{(k)}).
\end{equation}
\end{proposition}

\begin{proof}
All can be verified directly.
\end{proof}

If \(v_J^*\in V(G^*)\), the parent square of \(J\) is contained in one of the two squares. Since \(J\) has distance \(\ell(J)\) to each side of its parent square,
\begin{equation}\label{eq:bank-clearance}
 \ell(J)\le\min_{v\in\partial J}(y(v)-z_2),\qquad
 y(v_J^*)-z_2\ge 3\ell(J)/2 .
\end{equation}

For \(0\le t\le1\), set
\[
\begin{aligned}
	\xi_t^*
	&=(u_{0,n}^*-u_{1,n}^*)
	+t(u_{0,n}^*+u_{1,n}^*)
	&&\text{on }V(G^*),\\
	\zeta_t
	&=\sigma\bigl((1+t)^{q-1}u_n
	+(1-t)^{q-1}u_n\circ\rho_{z_1}\bigr)
	&&\text{on }V(G).
\end{aligned}
\]
Since \(u_{1,n}^*=u_{0,n}^*\circ\rho_{z_1}\),
the first term is antisymmetric and the second is
symmetric with respect to \(\rho_{z_1}\).

Since the \(q\)-harmonic equation is nonlinear,
the linear combination \(\xi_t^*\) need not be
\(q\)-harmonic on the original network.
We therefore choose new edge weights so that
\(\xi_t^*\) is harmonic on the resulting network.
The resulting energy is quadratic, so we call this
a \(2\)-network.

See \cite[(2.12)--(2.17) and Lemma~2.18]{LN12}
for a similar method for the difference of two
\(p\)-harmonic functions in Euclidean domains.

\begin{definition}[A \(2\)-network]\label{def:wall-linear-network}
Fix \(t\in[0,1]\). For \(e^*\in E(G^*)\), set \(d_1=(1+t)\Delta_{e^*}u_{0,n}^*\) and \(d_2=(1-t)\Delta_{e^*}u_{1,n}^*\), and let
\begin{equation}\label{eq:secant-conductance}
 a_{e^*}=c_{e^*}
 \begin{cases}
 (J_q(d_1)-J_q(d_2))/(d_1-d_2),&d_1\ne d_2,\\
 (q-1)|d_1|^{q-2},&d_1=d_2 .
 \end{cases}
\end{equation}
Using the vertices of \(G^*\) and its edges with \(a_{e^*}>0\), we define a \(2\)-network. For \(h^*:V(G^*)\to\R\), its current and energy are
\[
 \Lambda_{(a)}^* h^*(v^*)=-\sum_{e^*:\ e_*^-=v^*} a_{e^*}\Delta_{e^*}h^*,\quad
 E_{(a)}^*(h^*)=\sum_{e^*\in E(G^*)^{1/2}}a_{e^*}|\Delta_{e^*}h^*|^2 .
\]

	For \(f^*,g^*:V(G^*)\to\mathbb R\), we also write
	$
	E_{(a)}^*(f^*;g^*)
	=
	\sum_{e^*\in E(G^*)^{1/2}}
	a_{e^*}\Delta_{e^*}f^*
	\Delta_{e^*}g^*.
	$
	In particular,
	\(E_{(a)}^*(h^*)=E_{(a)}^*(h^*;h^*)\).

\end{definition}

\begin{proposition}\label{prop:wall-linear-equation}
(1) For \(0\le t\le1\), we have
\begin{equation}\label{eq:secant-current}
 \begin{aligned}
 a_{e^*}\Delta_{e^*}\xi_t^*&=\Delta_e\zeta_t&& (e\in E(G)),\\
 \Lambda_{(a)}^*\xi_t^*(v^*)&=0&& (v^*\text{ a square or hole center in }V(G^*)).
 \end{aligned}
\end{equation}

(2) We have \(\xi_t^*(m_e)=0\) for \(e\subset\{y=z_2\}\), \(m_e\in V(G^*)\), and
\[
 \xi_0^*\circ\rho_{z_1}=-\xi_0^*,\quad
 (u_{0,n}^*+u_{1,n}^*)\circ\rho_{z_1}=u_{0,n}^*+u_{1,n}^*.
\]
(3) The weights satisfy
\begin{equation}\label{eq:secant-bounds}
 c_q c_{e^*}|\Delta_{e^*}u_{0,n}^*|^{q-2}
 \le a_{e^*}
 \le C_q c_{e^*}(|\Delta_{e^*}u_{0,n}^*|+|\Delta_{e^*}u_{1,n}^*|)^{q-2}.
\end{equation}

\end{proposition}

\begin{proof}
(1) and (2) follow from direct computation. We only prove (3).

By \eqref{eq:secant-conductance} and \eqref{eq:local-wall-current},
on \(\{|d_1|+|d_2|=1\}\) the quotient \(a_{e^*}/c_{e^*}\) is continuous and positive. By this and homogeneity,
\[
 a_{e^*}\asymp_q c_{e^*}(|d_1|+|d_2|)^{q-2}.
\]
This implies \eqref{eq:secant-bounds}.
\end{proof}

For \(0<L\le r_0\), set
\[
  R_L=z+([-L,L]\times(0,L]),\quad A_L=(\lambda_\alpha\mu(Q_L(z)))^{1/q}.
\]
	Here and below, a triadic length is a number
	of the form \(3^{-k}\), \(k\in\mathbb Z\).
	Maxima, minima and oscillations of functions on
	\(G^*\) over a set \(B\) are taken over
	\(V(G^*)\cap B\).
	We first give an upper bound for
	$u_{0,n}^*+u_{1,n}^*$.


\begin{lemma}
For triadic \(3^{-(j+M)}\le L<r_0\) we have
\begin{equation}\label{eq:reciprocal-window-amplitude}
 u_{0,n}^*+u_{1,n}^*\le C A_L\qquad\text{on } R_L\cap V(G^*).
\end{equation}
Here \(C\) is independent of \(L,M\) and the graph.
\end{lemma}

\begin{proof}
Let \(Q^{(k)}\in\{Q_L(z),\rho_{z_1}Q_L(z)\}\), \(k=\log_3(1/L)\). Since \(u_{0,n}^*\) is zero on $\{y=z_2\}$, \eqref{eq:finite-cell-osc} gives
\[
 |u_{0,n}^*(v^*)|\le\osc_{V^*(Q^{(k)})}u_n^*
 \le C(\lambda_\alpha\mu(Q^{(k)}))^{1/q}
 \qquad(v^*\in V(G^*)\cap Q^{(k)}).
\]
By this and Lemma~\ref{lem:cell-masses} (1) we finish the proof.
\end{proof}

	For \(0<\tau\le1/2\) and triadic
	\(3^{-(j+M)}\le L<r_0\), set
	\[
	t_L(\tau)=\max_{v^*\in V(G^*)\cap R_L}
	\frac{|u_{0,n}^*(v^*)-u_{1,n}^*(v^*)|}
	{u_{0,n}^*(v^*)+u_{1,n}^*(v^*)+\tau A_L}.
	\]
		This ratio compares the difference of the two
		potentials with their sum on \(R_L\).
		The term \(\tau A_L\) prevents the denominator
		from becoming too small.
	
	Since \(u_{0,n}^*,u_{1,n}^*>0\) on
	\(R_L\cap V(G^*)\), we have
	\(0\le t_L(\tau)\le1\).

		The following proposition shows that \(t_L(\tau)\)
		decreases by a fixed factor when the scale is reduced.

\begin{proposition}\label{lem:one-scale}
	There are \(0<\tau\le1/2\), \(c_0>0\) and an
	integer \(m\ge20\), independent of the graph,
	such that for every triadic \(R<r_0\) and \(r=3^{-20}R\),
	\[
	j+M\ge\log_3(1/R)+m
	\quad\Longrightarrow\quad
		t_r(\tau)\le(1-\tau)t_R(\tau),\quad
		t_R(\tau)\ge c_0.
	\]
\end{proposition}

	We state the proposition here to indicate the goal
	of the remaining part of this section.
	The first inequality gives a fixed decrease of
	\(t_L(\tau)\) when the scale is reduced from
	\(R\) to \(r=3^{-20}R\), while the second gives
	a uniform positive lower bound for \(t_R(\tau)\).
	The next three subsections establish the estimates
	needed to prove these inequalities.
	We prove the proposition in the last subsection.
	In the proof of the main theorem, we iterate the
	first inequality and use the second, together with
	\(t_{R_0}(\tau)\le1\), to obtain a contradiction.

\subsection{\texorpdfstring{Cutoff functions on \(G^*\)}{Cutoff functions on G*}}
We use the construction in Section~\ref{sec:dual-in-square}
to obtain cutoff functions on \(G^*\) and control
their energies in the \(2\)-network.

\begin{definition}\label{def:wall-cutoff-sets}

For triadic \(r,s\) with \(3^{10}r<r_0\) and \(0<s\le r\), set
\[
 \begin{aligned}
 B_0(r,s)&=z+([-3r,3r]\times[s/3,3r]),\\
 B_1(r,s)&=z+([-9r,9r]\times[s/9,9r]),\\
 B_2(r,s)&=z+([-27r,27r]\times[s/27,27r]),\\
 B_3(r,s)&=z+([-3^{10}r,3^{10}r]\times[3^{-10}s,3^{10}r]).
 \end{aligned}
\]
Write \(B_i=B_i(r,s)\) when \(r,s\) are fixed, and \(\widehat E(B_i)=\widehat E(V(G)\cap B_i)\).
\end{definition}

For \(3^{-n}\le r=3^{-k}\le r_0\) triadic and \(e\in E(G)\), put
\[
 \mathcal Q(e,r)=
 \left\{Q^{(k)}\in\mathcal Q_k:
 \begin{array}{l}
 Q^{(k)}\subset\rho_{z_1}Q_{r_0}(z)\cup Q_{r_0}(z),\\
 e\subset\partial Q^{(n)}\text{ for some }Q^{(n)}\in\mathcal Q_n,\ Q^{(n)}\subset Q^{(k)}
 \end{array}
 \right\}.
\]

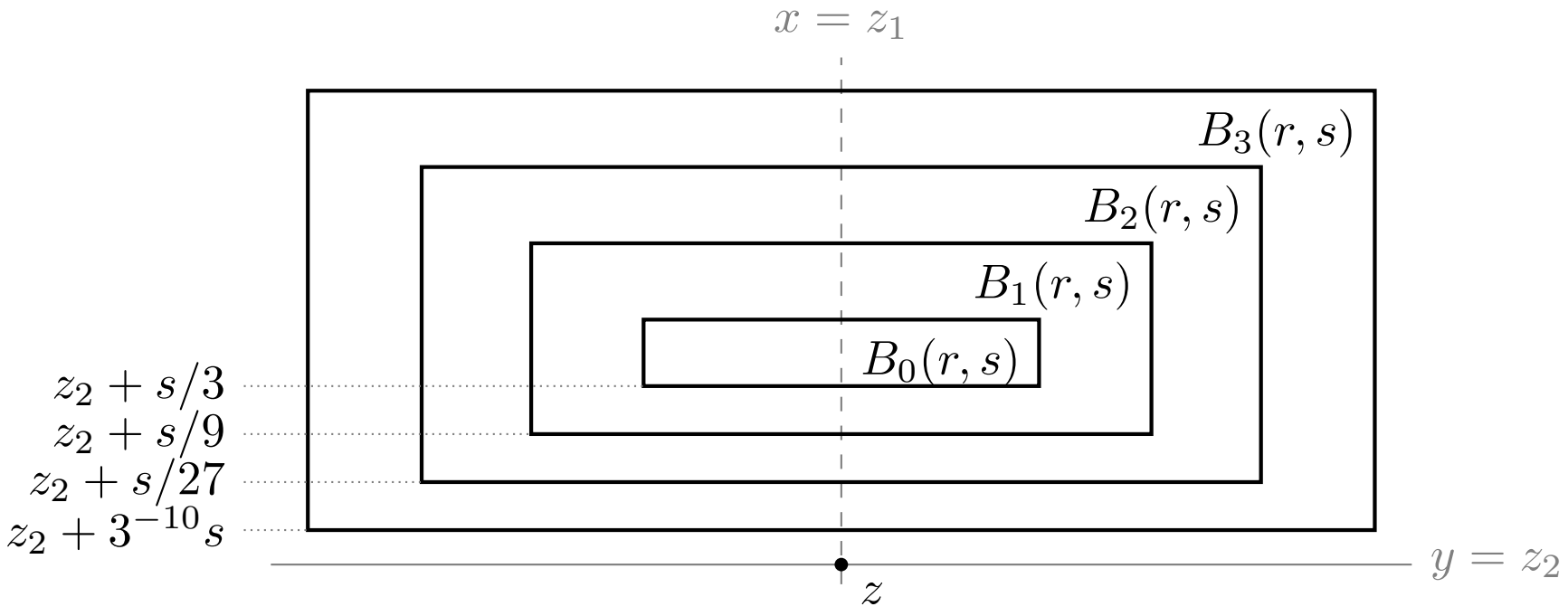
\begin{figure}[!htbp]
\centering
\begin{tikzpicture}[x=1.04cm,y=.9cm,every node/.style={font=\small}]
 \draw[gray,dashed] (0,-.16)--(0,4.12) node[above] {\(x=z_1\)};
 \draw[gray] (-4.01,0)--(4.01,0) node[right] {\(y=z_2\)};
 \fill (0,0) circle (1.4pt) node[below right] {\(z\)};
 \draw[thick] (-3.75,.28) rectangle (3.75,3.85);
 \draw[thick] (-2.95,.67) rectangle (2.95,3.23);
 \draw[thick] (-2.18,1.06) rectangle (2.18,2.61);
 \draw[thick] (-1.39,1.45) rectangle (1.39,1.99);
 \node[below left] at (3.75,3.85) {\(B_3(r,s)\)};
 \node[below left] at (2.95,3.23) {\(B_2(r,s)\)};
 \node[below left] at (2.18,2.61) {\(B_1(r,s)\)};
 \node[below left] at (1.39,1.99) {\(B_0(r,s)\)};
 \draw[gray,densely dotted] (-4.2,1.45)--(-1.39,1.45);
 \draw[gray,densely dotted] (-4.2,1.06)--(-2.18,1.06);
 \draw[gray,densely dotted] (-4.2,.67)--(-2.95,.67);
 \draw[gray,densely dotted] (-4.2,.28)--(-3.75,.28);
 \node[left] at (-4.2,1.45) {\(z_2+s/3\)};
 \node[left] at (-4.2,1.06) {\(z_2+s/9\)};
 \node[left] at (-4.2,.67) {\(z_2+s/27\)};
 \node[left] at (-4.2,.28) {\(z_2+3^{-10}s\)};
\end{tikzpicture}
\caption{The four rectangles and the heights of their bottom sides.}
\label{fig:wall-rectangles}
\end{figure}

\begin{proposition}[The cutoff functions on \(G^*\)]\label{prop:wall-cutoff}
	Fix \(r=3^{-k}\le r_0\), \(k\le n\), and let
	\(V_0,V_1\) be as in Definition~\ref{def 2.5}, with $G_n^*$ replaced by $G^*$.
	Recall that the points in \(V_1\) have label \(1\)
	and the other points in \(r\mathbb Z^2\) have label \(0\).
 There is a function \(\chi^*:V(G^*)\to[0,1]\) with the following properties. 

(1) If the vertices of every \(Q^{(k)}\in\mathcal Q(e,r)\) have common label \(b\in\{0,1\}\), then \(\chi^*(e_*^-)=\chi^*(e_*^+)=b\). 

(2) At a hole center \(v_J^*\) with \(\ell(J)\ge r\), $\chi^*(v^*_J)$ is the common label on \(\partial J\cap r\mathbb Z^2\). 

(3) There exists a constant $C>0$ such that 
\[
 E_q^*(\chi^*)\le C\,\#\left\{Q^{(k)}\in\mathcal Q_k:
 \begin{array}{l}
 Q^{(k)}\subset Q_{r_0}(z)\cup\rho_{z_1}Q_{r_0}(z),\\
 \text{its four corners have both labels }0,1
 \end{array}
 \right\}.
\]
\end{proposition}

\begin{proof}
Use the same argument as in the proof of Lemma \ref{lem:square-cutoffs}.
\end{proof}


\begin{lemma}\label{lem:comparison-cutoff}
If \(3^{-(j+M)}\le s/3^5\), there is \(0\le\chi^*\le1\) on \(V(G^*)\) with \(E_q^*(\chi^*)\le C_{s/r}\). Here the constant \(C_{s/r}\) is independent of \(M\) and the graph. For each \(e\in E(G)^{1/2}\),
\[
 \begin{aligned}
 e\in\widehat E(B_2)&\ \Longrightarrow\quad \chi^*(e_*^-)=\chi^*(e_*^+)=1,\\
  &\hphantom{\ \Longrightarrow\quad} \mathcal Q(e,3^4r)\subset\{\rho_{z_1} Q_{3^4r}(z),Q_{3^4r}(z)\},\\
 \max\{\chi^*(e_*^-),\chi^*(e_*^+)\}>0&\ \Longrightarrow\quad e_*^-,e_*^+\in B_3,\\
  &\hphantom{\ \Longrightarrow\quad} \mathcal Q(e,3^4r)\cap\{\rho_{z_1} Q_{3^4r}(z),Q_{3^4r}(z)\}\ne\varnothing .
 \end{aligned}
\]
\end{lemma}

\begin{proof}
Set \(k=\log_3(3^5/s)\) and use Proposition~\ref{prop:wall-cutoff} with
\[
 V_0=\bigcup_{e\in\widehat E(B_2)}
     \ \bigcup_{Q^{(k)}\in\mathcal Q(e,s/3^5)}
      (Q^{(k)}\cap (s/3^5)\mathbb Z^2).
\]
Thus
\[
 V_0\subset z+([-28r,28r]\times[8s/3^5,28r]).
\]
If \(v_J^*\in V(G^*)\), \(\ell(J)\ge s/3^5\) and \(\partial J\cap V_0\ne\varnothing\), \eqref{eq:bank-clearance} gives \(\ell(J)\le 27r\). Its parent lies in \(Q_{3^4r}(z)\) or \(\rho_{z_1}Q_{3^4r}(z)\). By Figure~\ref{fig:wall-hole-labels}, for \(Q^{(k)}\in\mathcal Q_k\) we have
\[
 Q^{(k)}\cap V_1\ne\varnothing
 \quad\Longrightarrow\quad
 Q^{(k)}\subset
 \bigl(Q_{3^4r}(z)\cup\rho_{z_1}Q_{3^4r}(z)\bigr)\cap\{y\ge z_2+s/3^4\}.
\]
\begin{figure}[!htbp]
\centering
\begin{tikzpicture}[x=.83cm,y=.76cm,every node/.style={font=\small}]
 \draw[gray] (-.65,0)--(4.3,0) node[right] {\(y=z_2\)};
 \draw (0,.4) rectangle (3.9,4.3);
 \fill[black!8] (1.3,1.7) rectangle (2.6,3);
 \draw[thick] (1.3,1.7) rectangle (2.6,3);
 \node at (1.95,2.38) {\(J\)};
 \foreach \a in {1.3,1.95,2.6}
  \fill (\a,1.7) circle (1.45pt) (\a,3) circle (1.45pt);
 \fill (1.3,2.35) circle (1.45pt) (2.6,2.35) circle (1.45pt);
 \draw[thick] (1.95,3) circle (3.7pt);
 \node[above] at (1.95,3.1) {\(v\in V_0\cap\partial J\)};
 \draw[<->] (1.06,.41)--(1.06,1.69) node[midway,left] {\(\ell(J)\)};
 \draw[<->] (3.03,1.71)--(3.03,2.99) node[midway,right] {\(\ell(J)\)};
 \node[anchor=west] at (4.28,2.62) {\(\partial J\cap(s/3^5)\mathbb Z^2\subset V_1\)};
 \node[anchor=west] at (4.28,1.64) {\(\displaystyle y(v)-z_2\le 2\min_{w\in\partial J}(y(w)-z_2)\)};
\end{tikzpicture}
\caption{For a marked \(v\in\partial J\) with \(\ell(J)\ge s/3^5\), add the grid points on \(\partial J\) to \(V_1\). The outer square is the parent of \(J\).}
\label{fig:wall-hole-labels}
\end{figure}
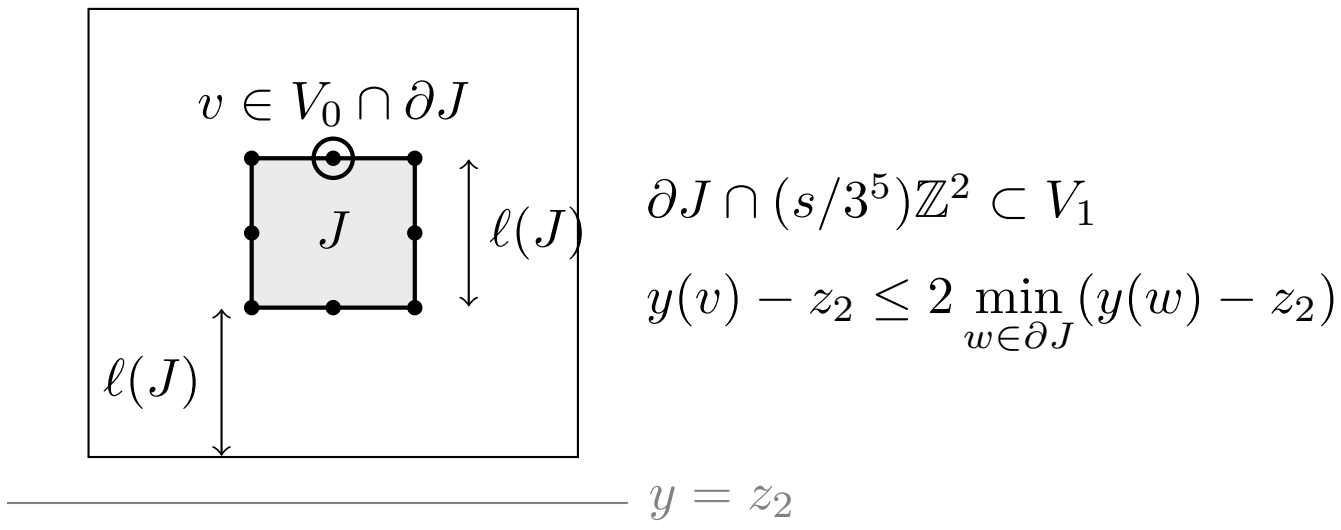

For \(e\in\widehat E(B_2)\), all vertices of the squares in \(\mathcal Q(e,s/3^5)\) belong to \(V_0\). Proposition~\ref{prop:wall-cutoff} implies \(\chi^*(e_*^-)=\chi^*(e_*^+)=1\) and
\[
 E_q^*(\chi^*)\le 2C(3^9r/s)^2.
\]

If $e\in E(G)^{1/2}$ satisfies $\max\{\chi^*(e_*^-),\chi^*(e_*^+)\}>0$, some square in \(\mathcal Q(e,s/3^5)\) meets \(V_1\). In this case \(m_e\) lies in \(Q_{3^4r}(z)\cup\rho_{z_1}Q_{3^4r}(z)\) at height at least \(z_2+s/3^4\), and by \eqref{eq:bank-clearance} both ends of \(e^*\) lie in \(B_3\). The two claims about \(\mathcal Q(e,3^4r)\) follow from the containments above.
\end{proof}

Note that by \eqref{eq:child-mass} and Lemma~\ref{lem:cell-masses} (1),
\begin{equation}\label{eq:cover-mass}
 \mu(Q_r(z))\le\mu(Q_{3^4r}(z))\le\delta^{-4}\mu(Q_r(z)),\quad
 \mu(\rho_{z_1}Q_{3^4r}(z))\asymp\mu(Q_{3^4r}(z)).
\end{equation}

\begin{corollary}\label{cor:cutoff-energy}
If \(3^{-(j+M)}\le s/3^5\) and \(\chi^*\) satisfies the conclusions of Lemma~\ref{lem:comparison-cutoff}, then
\begin{equation}\label{eq:comparison-dual-cutoff}
 \sum_{\substack{e\in \widehat E(B_2)\ {\rm or}\\ \Delta_{e^*} \chi^*\ne0}}
 c_{e^*}(|\Delta_{e^*} u_{0,n}^*|+|\Delta_{e^*} u_{1,n}^*|)^q\le C A_r^q,\quad
 E_{(a)}^*(\chi^*)\le C'_{s/r} A_r^{q-2}.
\end{equation}
The constant $C$ is uniform in \(t,M,r\) and the graph. The constant \(C'_{s/r}\) is independent of \(t,M\) and the graph.
\end{corollary}

\begin{proof}

For each edge $e$ in the sum, Lemma~\ref{lem:comparison-cutoff} gives a retained square \(Q^{(n)}\subset\allowbreak Q_{3^4r}(z)\cup\rho_{z_1} Q_{3^4r}(z)\) with side \(e\). By \eqref{eq:dual-edge-share} and \(c_e\le2\), together with \eqref{eq:local-owned-energy}, \eqref{eq:finite-cell-energy} and \eqref{eq:cover-mass}, we have, for \(k=\log_3(1/(3^4r))\),
\[
 \begin{aligned}
 &\sum_{\substack{e\in \widehat E(B_2)\ {\rm or}\\ \Delta_{e^*} \chi^*\ne0}}
       c_{e^*}\bigl(|\Delta_{e^*}u_{0,n}^*|^q+|\Delta_{e^*}u_{1,n}^*|^q\bigr)\\
 &\quad\le 2\sum_{Q^{(k)}\in\{Q_{3^4r}(z),\rho_{z_1}Q_{3^4r}(z)\}}
              \sum_{i=0}^1 E_q^{*,Q^{(k)}}(u_{i,n}^*)\\
 &\quad=4\sum_{Q^{(k)}\in\{Q_{3^4r}(z),\rho_{z_1}Q_{3^4r}(z)\}}\mathsf E_n(Q^{(k)})
 \le C A_r^q.
 \end{aligned}
\]
Use \((a+b)^q\le2^{q-1}(a^q+b^q)\) for the first bound. By \eqref{eq:secant-bounds} and H\"older's inequality,
\begin{align*}
 E_{(a)}^*(\chi^*)&\le C_q\sum_{\Delta_{e^*}\chi^*\ne0}
 c_{e^*}(|\Delta_{e^*}u_{0,n}^*|+|\Delta_{e^*}u_{1,n}^*|)^{q-2}
 |\Delta_{e^*}\chi^*|^2\\
 &\le C_q\left(\sum_{\Delta_{e^*}\chi^*\ne0}
          c_{e^*}(|\Delta_{e^*}u_{0,n}^*|+|\Delta_{e^*}u_{1,n}^*|)^q\right)^{(q-2)/q}
          E_q^*(\chi^*)^{2/q}\\
 &\le C_q(C A_r^q)^{(q-2)/q}(C_{s/r})^{2/q}
 \le C'_{s/r}A_r^{q-2}.\qedhere
\end{align*}
\end{proof}

\subsection{A lower bound and a Harnack inequality}

	In this subsection, we first prove a lower bound
	for \(\max_{B_3(r,r)}|\xi_0^*|\), and then prove
	a Harnack inequality for \(\xi_t^*+b\).

\begin{figure}[htbp]
\centering
\begin{tikzpicture}[x=.79cm,y=.79cm,every node/.style={font=\small}]
 \fill[black!10] (0,1) rectangle (1,2);
 \draw[gray] (-3,0) rectangle (3,3);
 \draw (0,0)--(0,3);
 \draw[gray] (0,0) rectangle (1,1);
 \draw[gray] (0,1) rectangle (1,2);
 \draw[black,very thick] (0,1)--(0,2);
 \node[left] at (0,1.5) {$I_4(Q^{(k)})$};
 \node at (.5,1.5) {$Q^{(k)}$};
 \node[right] at (0,.5) {$Q_r(z)$};
 \node[above] at (-1.5,3) {$\rho_{z_1} Q_{3r}(z)$};
 \node[above] at (1.5,3) {$Q_{3r}(z)$};
 \node[below] at (0,0) {$x=z_1$};
 \begin{scope}[xshift=6cm,yshift=.45cm]
  \draw[gray] (-2,0) rectangle (2,2);
  \draw[black,very thick] (0,0)--(0,2) node[above] {$e\subset I_4(Q^{(k)})$};
  \draw[thick,->] (-1,1)--(1,1);
  \fill (-1,1) circle (1.5pt) node[above] {$e_*^-$};
  \fill (1,1) circle (1.5pt) node[above] {$e_*^+$};
  \fill[white] (0,1) circle (1.6pt);
  \draw (0,1) circle (1.6pt) node[below right] {$m_e$};
 \end{scope}
\end{tikzpicture}
\caption{The square \(Q^{(k)}=z+([0,r]\times[r,2r])\) and the edge \(e^*\) across its side \(I_4(Q^{(k)})\). Orient \(e\subset I_4(Q^{(k)})\) downwards.
Then \(e_*^+=\rho_{z_1}(e_*^-)\), \(\chi^*(e_*^-)=\chi^*(e_*^+)=1\), and \(\xi_0^*(e_*^+)=-\xi_0^*(e_*^-)\).}
\label{fig:axis-pair}
\end{figure}
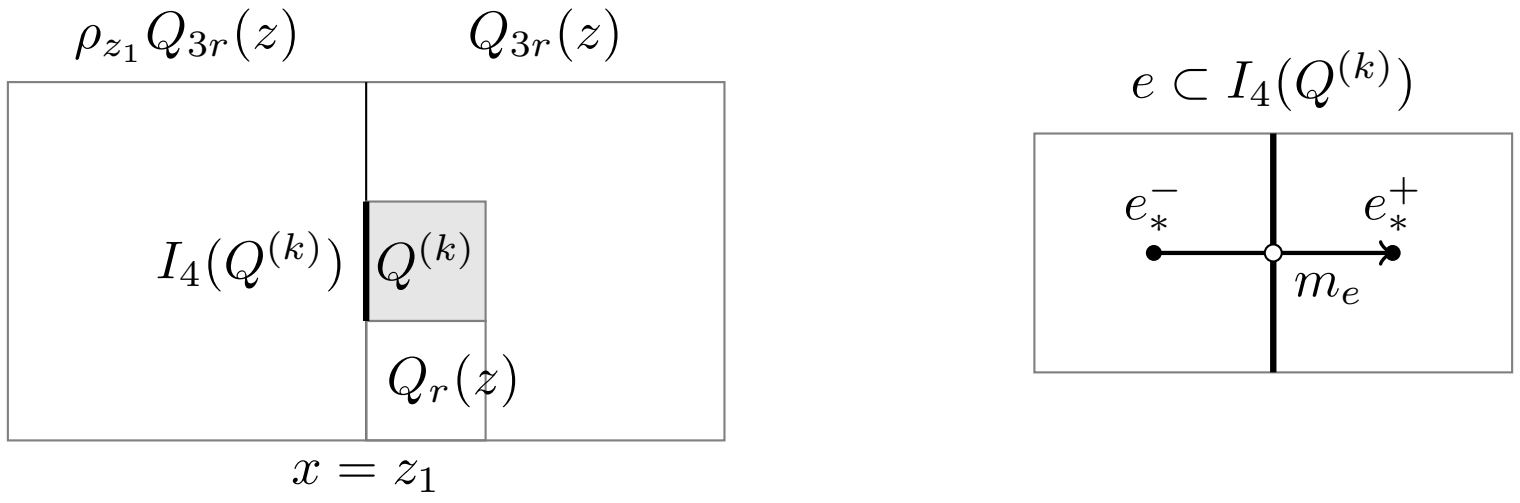

	Let \(k_1,c_1\) be the constants in \eqref{eq:cell-side}.

\begin{lemma}\label{lem:reciprocal-side-current}
For each triadic \(r\) with \(3^{10}r<r_0\) and \(j+M\ge\log_3(1/r)+\max\{5,k_1\}\),
\begin{equation}\label{eq:reciprocal-side-current}
 \max_{B_3(r,r)}\xi_0^*=\max_{B_3(r,r)}|\xi_0^*|\ge c A_r .
\end{equation}
Here \(c>0\) is independent of \(r,M\) and the graph.
\end{lemma}

\begin{proof}

Set \(k=\log_3(1/r)\) and \(Q^{(k)}=z+([0,r]\times[r,2r])\). Its side \(I_4(Q^{(k)})=\{z_1\}\times[z_2+r,z_2+2r]\) lies in \(B_2(r,r)\) (see Figure~\ref{fig:axis-pair}). By \eqref{eq:cell-side} and Lemma~\ref{lem:cell-masses} (1),
\begin{equation}\label{osc on centre line}
 \osc_{I_4(Q^{(k)})\cap V(Q^{(k)})}u_n
 \ge c_1\,(\lambda_\alpha\mu(Q^{(k)}))^{1/p}\ge c' A_r^{q-1}.
\end{equation}

Use \(\chi^*\) from Lemma~\ref{lem:comparison-cutoff} with \(s=r\). By \eqref{eq:comparison-dual-cutoff},
\[
 E_{(a)}^*(\chi^*)\le C A_r^{q-2}
\]

For any \(u^*:V(G^*)\to\R\), set \(\overline{u^*}_{e^*}=(u^*(e_*^-)+u^*(e_*^+))/2\). Note that for \(f^*,g^*:V(G^*)\to\R\),
\begin{equation}\label{eq 5.11}
 \Delta_{e^*}(f^*g^*)=
 \overline{f^*}_{e^*}\Delta_{e^*}g^*
 +\overline{g^*}_{e^*}\Delta_{e^*}f^*.
\end{equation}

Some edge \(e\subset I_4(Q^{(k)})\) has \(\Delta_e u_n\ne0\), so \(M_0:=\max_{B_3(r,r)}|\xi_0^*|>0\).
Let \(h^*=\operatorname{sgn}\xi_0^*+\xi_0^*/M_0\) with \(\operatorname{sgn}(0)=0\). 
	This choice gives
	\(\Delta_{e^*}\xi_0^*
	\Delta_{e^*}(\operatorname{sgn}\xi_0^*)\ge0\)
	and \(|h^*|\le2\) on \(B_3(r,r)\).

Note that \(E_{(a)}^*(\xi_0^*;(\chi^*)^2h^*)=0\). Apply \eqref{eq 5.11} to this to get
\begin{equation}\label{eq 5.12}
 \begin{aligned}
 &\sum_{e^*\in E(G^*)^{1/2}}a_{e^*}\overline{(\chi^*)^2}_{e^*}
   \left(\Delta_{e^*} \xi_0^*\,\Delta_{e^*} (\operatorname{sgn}\xi_0^*)+\frac{|\Delta_{e^*} \xi_0^*|^2}{M_0}\right)\\
 &\quad=-\sum_{e^*\in E(G^*)^{1/2}}a_{e^*}\Delta_{e^*} \xi_0^*\,
   \overline{h^*}_{e^*}\,\Delta_{e^*}((\chi^*)^2).
 \end{aligned}
\end{equation}
If \(\Delta_{e^*}\chi^*\ne0\), both endpoints are in \(B_3(r,r)\), so \(|\overline{h^*}_{e^*}|\le2\). Also
\[
 |\Delta_{e^*}((\chi^*)^2)|
 =(\chi^*(e_*^+)+\chi^*(e_*^-))|\Delta_{e^*}\chi^*|
 \le2\sqrt{\overline{(\chi^*)^2}_{e^*}}\,|\Delta_{e^*}\chi^*|.
\]
By Young's inequality,
\[
 4\sqrt{\overline{(\chi^*)^2}_{e^*}}\,|\Delta_{e^*} \xi_0^*|\,|\Delta_{e^*} \chi^*|
 \le \overline{(\chi^*)^2}_{e^*}|\Delta_{e^*} \xi_0^*|^2/M_0+4M_0 |\Delta_{e^*} \chi^*|^2 .
\]
Substitute these into \eqref{eq 5.12} to get
\begin{equation}\label{eq 5.13}
	\sum_{e^*\in E(G^*)^{1/2}}
	a_{e^*}\overline{(\chi^*)^2}_{e^*}
	\Delta_{e^*}\xi_0^*
	\Delta_{e^*}(\operatorname{sgn}\xi_0^*)
	\le 4M_0 E_{(a)}^*(\chi^*).
\end{equation}

For \(e\subset I_4(Q^{(k)})\), Lemma~\ref{lem:comparison-cutoff} implies \(\chi^*(e_*^\pm)=1\). Since \(e_*^+=\rho_{z_1}(e_*^-)\) and \(\rho_{z_1}(e^\pm)=e^\pm\),
\[
 a_{e^*}\Delta_{e^*}\xi_0^*=\Delta_e\zeta_0=2\sigma\Delta_e u_n
\]
by \eqref{eq:secant-current}. Thus,
\[
 \begin{aligned}
 4\osc_{I_4(Q^{(k)})\cap V(Q^{(k)})}u_n
 &\le4\sum_{e\subset I_4(Q^{(k)})}|\Delta_e u_n|
 \le 4M_0 E_{(a)}^*(\chi^*)
 \le C M_0 A_r^{q-2}.
 \end{aligned}
\]
Combine this with \eqref{osc on centre line} and divide by \(CA_r^{q-2}\) to get \(M_0\ge c A_r\).
\end{proof}

	We now prove a Harnack inequality for
	$\xi_t^*+b$, where $b\in\mathbb R$.

\begin{lemma}\label{lem:rectangle-paths}
For triadic \(s,r\) with \(0<s\le r\) and \(3^{10}r<r_0\), there are \(c'_{s/r}>0\) and an integer \(k'_{s/r}\ge0\), independent of \(M\) and the graph, such that the following holds. If \(j+M\ge\log_3(3^5/s)+k'_{s/r}\), there is a nonempty connected graph \(G_{B_1}^*\subset G^*\) such that
\begin{equation}\label{eq con}
 V(G^*)\cap B_0(r,s)\subset V(G_{B_1}^*),\quad e^*\in E(G_{B_1}^*)^{1/2}\ \Longrightarrow\ e\subset B_1.
\end{equation}
For a walk \(\pi=(v_0,e_1,v_1,\ldots,e_m,v_m)\) in \(G\), suppose \(v_0\) is an endpoint of \(e\in E(G)\) with \(e^*\in E(G_{B_1}^*)^{1/2}\), \(v_0,\ldots,v_{m-1}\in B_2\), and \(v_m\notin B_2\). Then
\begin{equation}\label{eq:exit}
 \sum_{i=1}^m|\Delta_{e_i}u_n|\ge c'_{s/r} A_r^{q-1}.
\end{equation}
\end{lemma}

\begin{proof}
Put \(k=\log_3(3^5/s)\le n\). Let \(G_{B_1}^*\) consist of the edges
\[
 \{e^*:e\subset\partial Q^{(n)},\ Q^{(n)}\in\mathcal Q_n,\ 
      Q^{(n)}\subset Q^{(k)}\subset B_1\text{ for some }Q^{(k)}\in\mathcal Q_k\}
\]
and their ends. Clearly, \(G_{B_1}^*\) is connected and nonempty.

Take \(v^*\in V(G^*)\cap B_0\). If \(v^*=v_{Q^{(n)}}^*\), take this \(Q^{(n)}\). If \(v^*=v_J^*\), take \(Q^{(n)}\) with the middle fine side of \(I_2(J)\). In both cases \(Q^{(n)}\) meets \(z+([-4r,4r]\times[s/3,3r])\) by \eqref{eq:bank-clearance}. Its level \(k\) square is contained in \(B_1\), so \(v^*\in V(G_{B_1}^*)\).

The second assertion in \eqref{eq con} is clear from the construction.

For \eqref{eq:exit}, note that \(d(v_0,v_m)\ge s/27\) and that, by Lemma~\ref{lem:comparison-cutoff}, every \(e_i\) is a side of a retained square of level \(n\) in \(Q_{3^4r}(z)\cup\rho_{z_1} Q_{3^4r}(z)\). Take \(\lambda=s/(3^7r)\) and \(k'_{s/r}=\max\{0,k_\lambda\}\), where $k_\lambda$ is as in \eqref{eq:path-osc}. Then
\[
 \sum_{i=1}^m|\Delta_{e_i}u_n|
 \ge\osc_\pi u_n\ge c_{s/r} A_{3^4r}^{q-1}
 \ge c'_{s/r} A_r^{q-1}.\qedhere
\]
\end{proof}

\begin{lemma}\label{lem:log-test}
For \(h^*>0,\ \chi^*\ge0\) on \(V(G^*)\),
\begin{equation}\label{eq:edge-square-test}
 \sum_{v^*\in V(G^*)}\frac{\chi^*(v^*)^2}{h^*(v^*)}\Lambda_{(a)}^* h^*(v^*)
 +\sum_{\substack{e^*\in E(G^*)^{1/2}\\\chi^*(e_*^-)=\chi^*(e_*^+)=1}}
     a_{e^*}|\Delta_{e^*}(\log h^*)|^2
 \le E_{(a)}^*(\chi^*).
\end{equation}
\end{lemma}

\begin{proof}
By \eqref{eq:current-pairing}, the first sum in the left-hand side of \eqref{eq:edge-square-test} is \(E_{(a)}^*(h^*;(\chi^*)^2/h^*)\). Note that
\[
 \begin{split}
 &|\Delta_{e^*}\chi^*|^2-\Delta_{e^*}h^*\cdot\Delta_{e^*}\bigl((\chi^*)^2/h^*\bigr)\\
 &\qquad=\frac{\bigl(\chi^*(e_*^+)h^*(e_*^-)-\chi^*(e_*^-)h^*(e_*^+)\bigr)^2}{h^*(e_*^-)h^*(e_*^+)} .
 \end{split}
\]
Also note that for \(\chi^*(e_*^-)=\chi^*(e_*^+)=1\), Cauchy--Schwarz yields
\[
 \begin{aligned}
 |\Delta_{e^*}(\log h^*)|^2
 &=\left|\int_{h^*(e_*^-)}^{h^*(e_*^+)}\frac{\dd z}{z}\right|^2\\
 &\le|\Delta_{e^*}h^*|\left|\int_{h^*(e_*^-)}^{h^*(e_*^+)}\frac{\dd z}{z^2}\right|
 =\frac{|\Delta_{e^*}h^*|^2}{h^*(e_*^-)h^*(e_*^+)} .
 \end{aligned}
\]
\eqref{eq:edge-square-test} follows from these observations, together with \eqref{eq:current-pairing}.
\end{proof}

\begin{lemma}[Harnack inequality]\label{lem:box} 
 Let \(s,r\) be triadic with \(0<s\le r\) and \(3^{10}r<r_0\). Let $b\in \mathbb{R}$. Suppose \(j+M\ge\log_3(3^5/s)+k'_{s/r}\) and \(\xi_t^*+b\ge0\) on \(B_3(r,s)\). Then there exists a constant $C_H(s/r)>0$ that depends only on the ratio $s/r$, such that
\[\max_{B_0(r,s)}(\xi_t^*+b)\le C_H(s/r)\min_{B_0(r,s)}(\xi_t^*+b).\]
\end{lemma}

\begin{proof}
Let \(h^*=(\xi_t^*+b)_++\varepsilon\), \(\varepsilon>0\), and let \(\chi^*\) be the cutoff function in Lemma~\ref{lem:comparison-cutoff}. Then the first sum in the left-hand side of \eqref{eq:edge-square-test} is $0$. In fact, when \(\chi^*(v^*)>0\), \(v^*\) and its neighbors lie in \(B_3\), where \(h^*=\xi_t^*+b+\varepsilon\). Thus \(\Lambda_{(a)}^*h^*(v^*)=0\) by \eqref{eq:secant-current}. 

Since \(\chi^*(e_*^\pm)=1\) on \(\widehat E(B_2)\), \eqref{eq:edge-square-test} yields
\[
 \sum_{e\in\widehat E(B_2)}a_{e^*}|\Delta_{e^*}(\log h^*)|^2
 \le E_{(a)}^*(\chi^*)\le C^{\prime}_{s/r}A_r^{q-2}.
\]

Now apply Lemma~\ref{lem:dual-contour-osc} with \(V'=V(G)\cap B_2\), \(G'^*=G_{B_1}^*\) and \(\ell_e=|\Delta_e u_n|\). 


Extend \(\log h^*\) and \(\zeta_t\) by zero to \(V(G_n^*)\) and \(V(G_n)\), respectively. 
We check the conditions. Lemma~\ref{lem:rectangle-paths} gives (C1) and (C2). 
	For (C3), take \(f=\zeta_t\) and use
	\eqref{eq:secant-current}.
Hence
\begin{equation}\label{eq 5.18}
 c'_{s/r}A_r^{q-1}\osc_{B_0}\log h^*
 \le\sum_{e\in\widehat E(B_2)}|\Delta_e u_n|\,|\Delta_{e^*}(\log h^*)|.
\end{equation}
By \eqref{eq:local-wall-current} and \eqref{eq:secant-bounds},
\[
 |\Delta_e u_n|^2=(c_{e^*})^2|\Delta_{e^*}u_{0,n}^*|^{2q-2}
 \le C a_{e^*}c_{e^*}|\Delta_{e^*}u_{0,n}^*|^q.
\]
Then by Cauchy--Schwarz, the right-hand side of \eqref{eq 5.18} is at most
\[
\begin{aligned}
 &C\left(\sum_{e\in\widehat E(B_2)}c_{e^*}|\Delta_{e^*}u_{0,n}^*|^q\right)^{1/2}
    \left(\sum_{e\in\widehat E(B_2)}a_{e^*}|\Delta_{e^*}(\log h^*)|^2\right)^{1/2}\\
 &\le C_{s/r}A_r^{q/2}A_r^{(q-2)/2}=C_{s/r}A_r^{q-1},
\end{aligned}
\]
On \(B_0\) we have \(h^*=\xi_t^*+b+\varepsilon\). Thus, taking $C_H(s/r)=\operatorname{exp}(\frac{C_{s/r}}{c'_{s/r}})$ we have
\[
 \max_{B_0}(\xi_t^*+b+\varepsilon)
 \le C_H(s/r)\min_{B_0}(\xi_t^*+b+\varepsilon).
\]
We prove the desired result by letting \(\varepsilon\downarrow 0\).
\end{proof}

\subsection{An estimate for the negative part near the bottom side}
	In this subsection, we estimate the negative part
	of $\xi_t^*$ near the bottom side.

We write \(B_3(r,0)=z+([-3^{10}r,3^{10}r]\times[0,3^{10}r])\).

\begin{lemma}\label{lem:bottom-strip}
There are \(C,\nu>0\) and an integer \(k_0\ge0\), independent of the graph, with the following property. If \(s,r\) are triadic with \(0<s\le r\), \(3^{10}r<r_0\) and \(j+M\ge\log_3(1/s)+k_0\), then
\[
 f_t^*=0\quad\text{on }B_3(r,0)\cap\{y\ge z_2+s\}
 \quad\Longrightarrow\quad
 \max_{R_r} f_t^*\le C\cdot (s/r)^\nu\max_{B_3(r,0)}f_t^* .
\]
Here \(f_t^*=(-\xi_t^*)_+,\> 0\le t \le 1\).
\end{lemma}

\begin{proof}

	We first construct a cutoff function and estimate
	the energy of the edges in \(E_{f_t^*}^{1/2}\).
	We may increase \(k_0\), if necessary, so that
	\(k_0\ge k_{1/9}\).

Let
\[
 \begin{aligned}
 V'&=V(G)\cap\bigl(z+([-2r,2r]\times[0,2r])\bigr),\\
 V_0&=r\mathbb Z^2\cap\bigl(z+((-9r,9r)\times[0,9r))\bigr).
 \end{aligned}
\]

Now use \(V_0\) in Proposition~\ref{prop:wall-cutoff} to define a cutoff function $\chi^*$. Note that if \(v_J^*\in V(G^*)\), \(\ell(J)\ge r\), and \(\partial J\cap V_0\ne\varnothing\), then the parent of \(J\) lies in \(Q_{9r}(z)\) or \(\rho_{z_1} Q_{9r}(z)\). Thus \(\partial J\cap r\mathbb Z^2\subset V_0\) and \(V_1=V_0\).

For \(e\in\widehat E(V')\), all vertices of the squares in \(\mathcal Q(e,r)\) lie in \(V_0\). Each retained square of side \(r\) with a vertex in \(V_0\) lies in \(Q_{9r}(z)\cup\rho_{z_1} Q_{9r}(z)\). Hence
\begin{equation}\label{eq 5.19}
 \chi^*(e_*^-)=\chi^*(e_*^+)=1\quad(e\in\widehat E(V'));
 \quad E_q^*(\chi^*)\le C\cdot2\cdot9^2.
\end{equation}
If \(\max\{\chi^*(e_*^-),\chi^*(e_*^+)\}>0\), some square in \(\mathcal Q(e,r)\) has a vertex in \(V_0\). Thus \(m_e\in Q_{9r}(z)\cup\rho_{z_1} Q_{9r}(z)\). By \eqref{eq:bank-clearance}, \(|e_*^\pm-m_e|_\infty\le9r/2\), so \(e_*^\pm\in B_3(r,0)\).
Set
\[
 E_{f_t^*}^{1/2}
 =\bigl\{e\in E(G)^{1/2}:
      (e\in\widehat E(V')\text{ or }\Delta_{e^*}\chi^*\ne0),\       \max\{f_t^*(e_*^-),f_t^*(e_*^+)\}>0\bigr\}.
\]
If \(e\in E_{f_t^*}^{1/2}\), choose \(v^*\in\{e_*^-,e_*^+\}\) with \(f_t^*(v^*)>0\). Then \(0<y(v^*)-z_2<s\). By \eqref{eq:bank-clearance} and \(3^{-n}\le s\),
\[
 y(m_e)-z_2\le
 \begin{cases}
 y(v^*)-z_2+3^{-n}/2,& v^*=v_{Q^{(n)}}^*,\\
 \frac43(y(v^*)-z_2),& v^*=v_J^*
 \end{cases}
 \ \le\ 3s/2 .
\]
Thus a level \(n\) retained square with side \(e\) in \(Q_{9r}(z)\cup\rho_{z_1}Q_{9r}(z)\) lies below \(y=z_2+3s\). Put \(k=\log_3(1/(3s))\).  

At each of the \(\log_3(3r/s)\) subdivisions, the three children meeting \(y=z_2\) therefore have at most \(1-5\delta\) times the mass of their parent. 

By \eqref{eq:dual-edge-share}, \eqref{eq:local-owned-energy}, \eqref{eq:finite-cell-energy} and \eqref{eq:cover-mass},
\begin{equation}\label{eq:negative-row-energy}
 \begin{aligned}
 &\sum_{e\in E_{f_t^*}^{1/2}}c_{e^*}(|\Delta_{e^*}u_{0,n}^*|+|\Delta_{e^*}u_{1,n}^*|)^q\\
 &\quad\le 2^q\sum_{\substack{Q^{(k)}\subset Q_{9r}(z)\cup\rho_{z_1}Q_{9r}(z)\\Q^{(k)}\cap\{y=z_2\}\ne\varnothing}}
       \sum_{i=0}^1 E_q^{*,Q^{(k)}}(u_{i,n}^*)\\
 &\quad\le C(1-5\delta)^{\log_3(3r/s)} A_r^q.
 \end{aligned}
\end{equation}

	Next, we use the harmonicity of \(\xi_t^*\)
	to estimate the energy of its negative part
	\(f_t^*\).

Note that if \(f_t^*(v^*)=0\), then \(\Lambda_{(a)}^*f_t^*(v^*)\le0\). If \(f_t^*(v^*)>0\) and \(\chi^*(v^*)>0\), then \(v^*\) is a center and we have
\[
 \Lambda_{(a)}^*f_t^*(v^*)\le-\Lambda_{(a)}^*\xi_t^*(v^*)=0.
\]
Thus by \eqref{eq:current-pairing}, \(E_{(a)}^*(f_t^*;(\chi^*)^2f_t^*)\le0\). On each edge $e\in E(G)$, we have the following equation
\[
 \begin{aligned}
 \Delta_{e^*}f_t^*\,\Delta_{e^*}\bigl((\chi^*)^2f_t^*\bigr)
 &=|\Delta_{e^*}(\chi^* f_t^*)|^2\\
 &\qquad-f_t^*(e_*^-)f_t^*(e_*^+)|\Delta_{e^*}\chi^*|^2 .
 \end{aligned}
\]
Note that on \(\widehat E(V')\), \(\Delta_{e^*}(\chi^*f_t^*)=\Delta_{e^*}f_t^*\). Also note that if \(f_t^*(e_*^-)f_t^*(e_*^+)\allowbreak|\Delta_{e^*}\chi^*|^2>0\), then \(e\in E_{f_t^*}^{1/2}\) and \(e_*^\pm\in B_3(r,0)\). By \eqref{eq:secant-bounds}, H\"older's inequality and \(E_q^*(\chi^*)\le C\),
\begin{equation}\label{eq:negative-energy}
 \begin{aligned}
 \sum_{e\in\widehat E(V')}a_{e^*}|\Delta_{e^*} f_t^*|^2
 &\le E_{(a)}^*(\chi^* f_t^*)\le
     \sum_{e^*\in E(G^*)^{1/2}} a_{e^*}f_t^*(e_*^-)f_t^*(e_*^+)|\Delta_{e^*}\chi^*|^2\\
 &\le C\left(\sum_{e\in E_{f_t^*}^{1/2}}c_{e^*}(|\Delta_{e^*} u_{0,n}^*|+|\Delta_{e^*} u_{1,n}^*|)^q\right)^{(q-2)/q}
       \bigl(\max_{B_3(r,0)}f_t^*\bigr)^2.
 \end{aligned}
\end{equation}

Finally, we apply Lemma~\ref{lem:dual-contour-osc}
with \(\ell_e=|\Delta_eu_n|\), where \(G'^*\)
is given by the dual edges in \(G_n^*\) corresponding to edges $e\in E(G)$ in \(Q_r(z)\cup\rho_{z_1} Q_r(z)\) and their endpoints. Clearly, \(G'^*\) is connected and contains \((V(G^*)\cap R_r)\cup\{v_{J_\alpha}^*\}\). 
	For the application of Lemma~\ref{lem:dual-contour-osc},
	extend \(f_t^*\) and \(-\zeta_t\) to \(V(G_n^*)\)
	and \(V(G_n)\), respectively, by setting them equal
	to zero outside \(V(G^*)\) and \(V(G)\).

Now we check the conditions of Lemma \ref{lem:dual-contour-osc}. (C1) is obvious.
For (C2), 
by Lemma \ref{lem:path-osc} with \(\lambda=1/9\) and \(k_0\ge k_{1/9}\), we take \(L=cA_r^{q-1}\), where $c$ is a constant.
	For (C3), take \(f=-\zeta_t\) and use
	\eqref{eq:secant-current}.

By \eqref{eq:local-wall-current} and \eqref{eq:secant-bounds},
\[
 |\Delta_e u_n|^2=(c_{e^*})^2|\Delta_{e^*}u_{0,n}^*|^{2q-2}
 \le C a_{e^*}c_{e^*}|\Delta_{e^*}u_{0,n}^*|^q .
\]
Now using Lemma \ref{lem:dual-contour-osc}, the above estimate, Cauchy--Schwarz, \eqref{eq:negative-energy} and \eqref{eq:negative-row-energy} in order, we get
\begin{align*}
 cA_r^{q-1}\max_{R_r} f_t^*
 &\le \sum_{e\in\widehat E(V')}|\Delta_e u_n|\,|\Delta_{e^*} f_t^*|\\
 &\le C\left(\sum_{e\in E_{f_t^*}^{1/2}}c_{e^*}|\Delta_{e^*} u_{0,n}^*|^q\right)^{1/2}
        \left(\sum_{e\in\widehat E(V')}a_{e^*}|\Delta_{e^*} f_t^*|^2\right)^{1/2}\displaybreak[2]\\
 &\le C\left(\sum_{e\in E_{f_t^*}^{1/2}}c_{e^*}(|\Delta_{e^*} u_{0,n}^*|+|\Delta_{e^*} u_{1,n}^*|)^q\right)^{1/p}
        \max_{B_3(r,0)}f_t^*\\
 &\le C(1-5\delta)^{\log_3(3r/s)/p} A_r^{q-1}\max_{B_3(r,0)}f_t^* .
\end{align*}
Here we use \(1/2+(q-2)/(2q)=1/p\). Divide by \(cA_r^{q-1}\) and take \(\nu=-p^{-1}\log_3(1-5\delta)\) to finish the proof.
\end{proof}

\subsection{Contraction and proof of the main theorem}

	We now prove Proposition~\ref{lem:one-scale}
	and then finish the proof of Theorem~\ref{thm:main}.

\begin{proof}[Proof of Proposition~\ref{lem:one-scale}]
By \eqref{eq:reciprocal-window-amplitude} and \eqref{eq:child-mass}, there exists a constant $C_1>0$ such that 
\[
 u_{0,n}^*+u_{1,n}^*+A_R\le C_1 A_R\quad\text{on }R_R;\quad
 A_r\ge\delta^{20/q}A_R .
\]
Fix triadic \(s/r\le3^{-9}\) with \(CC_1(s/r)^\nu\le \frac{1}{2}\delta^{20/q}\), where \(C,\nu\) are from Lemma~\ref{lem:bottom-strip}. Choose \(m\) so that
\[
 j+M\ge\log_3(1/R)+m
 \quad\Longrightarrow\quad j+M\ge\log_3(1/s)+\max\{k_0,5+k'_{s/(3^9r)},k_1\}.
\]

	Let \(\tau\) be chosen later, and write
	\(t_L=t_L(\tau)\).
 Set \(t=(1-\tau)t_R\) and \(b=C_1\tau t_R A_R\). By the definition of \(t_R\), on \(R_R\) we have
\[
 \begin{aligned}
 \xi_t^*&=\xi_0^*+(1-\tau)t_R(u_{0,n}^*+u_{1,n}^*)\\
 &\ge-t_R(u_{0,n}^*+u_{1,n}^*+\tau A_R)+(1-\tau)t_R(u_{0,n}^*+u_{1,n}^*)\\
 &=-\tau t_R(u_{0,n}^*+u_{1,n}^*+A_R)\ge-b .
 \end{aligned}
\]
Note that
\[
 \begin{gathered}
 B_3(3^9r,s)\subset R_R,\\
 B_3(r,r)\cup\bigl(B_3(r,0)\cap\{y\ge z_2+s\}\bigr)\subset B_0(3^9r,s).
 \end{gathered}
\]
Since \(\xi_t^*+b\ge\xi_0^*\) on \(B_3(r,r)\subset B_0(3^9r,s)\), Lemmas~\ref{lem:box} and~\ref{lem:reciprocal-side-current} give
\[
 \min_{B_0(3^9r,s)}(\xi_t^*+b)
 \ge \frac{\max_{B_3(r,r)}\xi_0^*}{C_H(s/(3^9r))}
 \ge \frac{c A_r}{C_H(s/(3^9r))}.
\]
Choose \(\tau\in(0,1/2]\) with \(C_1\tau\le c\delta^{20/q}C_H(s/(3^9r))^{-1}\). Then
\[
 b\le C_1\tau A_R\le c\delta^{20/q} A_RC_H(s/(3^9r))^{-1}
 \le c A_rC_H(s/(3^9r))^{-1}.
\]
Thus \(f_t^*=0\) on \(B_0(3^9r,s)\). The bound \(\xi_t^*\ge-b\) on \(R_R\) and \(f_t^*=0\) at \(\{y=z_2\}\) yield \(f_t^*\le b\) on \(B_3(r,0)\).
Lemma~\ref{lem:bottom-strip} and the choice of \(s/r\) give
\[
 \max_{R_r}f_t^*\le C(s/r)^\nu b
 \le \tfrac12\tau t_R A_r\le\tau t A_r .
\]
On \(R_r\) it follows that
\[
 \xi_0^*+t(u_{0,n}^*+u_{1,n}^*)=\xi_t^*\ge-\tau t A_r.
\]
Apply this at \(v^*\in V(G^*)\cap R_r\) and \(\rho_{z_1}(v^*)\) and use Proposition~\ref{prop:wall-linear-equation} (2). Then
\[
 |\xi_0^*|\le t(u_{0,n}^*+u_{1,n}^*+\tau A_r) \quad (\text{on $R_r$}).
\]
That is, \(t_r\le t=(1-\tau)t_R\).
By Lemma~\ref{lem:reciprocal-side-current} and \(B_3(r,r)\subset R_R\),
\[
 t_R\ge\frac{\max_{B_3(r,r)}\xi_0^*}{C_1 A_R}
 \ge\frac{cA_r}{C_1A_R}\ge\frac{c\delta^{20/q}}{C_1}.
\]
Taking \(c_0=c\delta^{20/q}/C_1\) finishes the proof.
\end{proof}

\begin{proof}[Proof of Theorem~\ref{thm:main}]
Take \(k\) from Lemma~\ref{lem:positive-bank-pair} and \(\tau,c_0,m\) from Proposition~\ref{lem:one-scale}. Fix \(N\) with \((1-\tau)^N<c_0\) and take \(M\ge k+1+20N+m\). Choose \(n,\alpha\) by Proposition~\ref{prop:finite-cell-estimates}. Set
\[
 R_i=3^{-20i-1}r_0=3^{-(j+k+20i+1)},\qquad 0\le i\le N.
\]
For every \(i\le N\),
\[
 j+M\ge j+k+20N+1+m\ge\log_3(1/R_i)+m.
\]
Therefore Proposition \ref{lem:one-scale} implies \(t_{R_{i+1}}\le(1-\tau)t_{R_i}\) for \(i<N\), while \(t_{R_N}\ge c_0\). Since \(t_{R_0}\le1\), we have
\[
 c_0\le t_{R_N}\le (1-\tau)^N t_{R_0}\le (1-\tau)^N<c_0 .
\]
A contradiction.
\end{proof}

\section*{Declaration of AI use}

Our starting idea was to combine the necessary condition for
attainment established by Murugan and Shimizu~\cite[Theorem~1.7(i)]{MS}
with Kwapisz's results on $p$-resistance and planar network
duality~\cite{Kwap}. We explored this through mathematical
discussions with OpenAI's GPT-6, which helped us develop an initial
proof of Theorem~\ref{thm:main}. We then substantially reworked
and simplified the proof ourselves, working out most of the
arguments in Sections~\ref{sec:tangent} and~\ref{sec:hole}. As a result, the current proof no longer relies on the Murugan-Shimizu condition. We developed the proofs in
Section~\ref{sec:wall} with the assistance of GPT-6.
We also used GPT-6 to help revise the manuscript.
We take full responsibility for the manuscript.

\end{document}